\documentclass{article}
\usepackage{amsmath}
\usepackage{graphicx} 
\usepackage{amsmath,amsfonts, amsthm,amssymb}
\newtheorem{example}{Example}
\usepackage[margin=1in]{geometry}
\usepackage{microtype}
\usepackage{xcolor}
\usepackage{mathtools}

\usepackage{subcaption}
\usepackage{mathtools}
\DeclareSymbolFontAlphabet{\amsmathbb}{AMSb}%

\usepackage{cleveref}

\newcommand{\R}{\mathbb{R}} 

\newcommand{\C}{\amsmathbb{C}}
\newcommand{\N}{\amsmathbb{N}}

\newcommand{\IS}{\amsmathbb{S}}
\newcommand{\IT}{\amsmathbb{T}}

\newcommand{\inj}{\mathrm{Inj}(M)}
\newcommand\numberthis{\addtocounter{equation}{1}\tag{\theequation}}

\newcommand{\cA}{\mathcal{A}}
\newcommand{\cB}{\mathcal{B}}

\newcommand{\cF}{\mathcal{F}}

\newcommand{\cK}{\mathcal{K}}

\newcommand{\cO}{\mathcal{O}}

\newcommand{\cR}{\mathcal{R}}

\newcommand{\cZ}{\mathcal{Z}}

\usepackage{aliascnt}

\newtheorem{theorem}{Theorem}[section]

\newaliascnt{remark}{theorem}
\newtheorem{remark}[remark]{Remark}
\aliascntresetthe{remark}

\newaliascnt{definition}{theorem}
\newtheorem{definition}[definition]{Definition}
\aliascntresetthe{definition}

\newaliascnt{lemma}{theorem}
\newtheorem{lemma}[lemma]{Lemma}
\aliascntresetthe{lemma}

\newaliascnt{proposition}{theorem}
\newtheorem{proposition}[proposition]{Proposition}
\aliascntresetthe{proposition}

\newaliascnt{corollary}{theorem}
\newtheorem{corollary}[corollary]{Corollary}
\aliascntresetthe{corollary}

\newaliascnt{assum}{theorem}
\newtheorem{assum}[assum]{Assumption}
\aliascntresetthe{assum}

\crefname{theorem}{theorem}{theorems}
\crefname{remark}{remark}{remarks}
\crefname{definition}{definition}{definitions}
\crefname{lemma}{lemma}{lemmas}
\crefname{proposition}{proposition}{propositions}
\crefname{corollary}{corollary}{corollaries}
\crefname{assum}{assumption}{assumptions}

\Crefname{theorem}{Theorem}{Theorems}
\Crefname{remark}{Remark}{Remarks}
\Crefname{definition}{Definition}{Definitions}
\Crefname{lemma}{Lemma}{Lemmas}
\Crefname{proposition}{Proposition}{Propositions}
\Crefname{corollary}{Corollary}{Corollaries}
\Crefname{assum}{Assumption}{Assumptions}

\newcommand{\ipm}[2]{\langle #1, #2 \rangle_{L^2(M)}}

\newcommand{\dd}{\,\mathrm{d}}

\newcommand{\norm}[2]{\| #1 \|_{#2}}

\def\dg{d_\mathsf{g}}
\def\dlb{\Delta}
\def\Cloc{C_{\mathrm{loc}}}
\def\Vloc{\mathrm{Var}_{\operatorname{loc}}}
\def\Mat{\mathrm{Mat}}
\def\g{\mathsf{g}}
\def\Hst{\widehat{H}}
\def\Hlt{\widetilde{H}}
\def\Hf{H_{\mathrm{F}}}
\def\Hstt{\widehat{H}_{\mathrm{loc}}}
\def\Ric{\operatorname{Ric}}

\DeclareMathOperator{\E}{\amsmathbb{E}} 
\DeclareMathOperator{\Var}{\mathsf{Var}} 
\DeclareMathOperator{\Cov}{\mathsf{Cov}}

\let \P \relax
\DeclareMathOperator{\P}{\amsmathbb{P}}
\usepackage{authblk}

\title{From stationarity to local radiality: Whittle--Matérn Gaussian random fields on closed Riemannian manifolds}
\author[1]{Erik Jansson}
\author[2]{Alexander Lewis}
\author[3]{Mike Pereira\thanks{Corresponding author: mike.pereira@minesparis.psl.eu}}

\affil[1]{Department of Applied Mathematics and Theoretical Physics, University of Cambridge, Cambridge, United Kingdom}
\affil[2]{Department of Mathematical Sciences, Chalmers University of Technology and University of Gothenburg, Gothenburg, Sweden}
\affil[3]{Center for Statistics and Images, Mines Paris, PSL University, Fontainebleau, France}

\begin{document}    
\maketitle
\begin{abstract}
Whittle--Matérn Gaussian random fields are the counterparts, on compact Riemannian manifolds, of Gaussian random fields with a Matérn covariance function on $\mathbb{R}^d$, and are defined as solutions to a specific stochastic partial differential equation.
A natural question is whether stationarity and isotropy of the covariance carry over from the Euclidean setting to the Riemannian setting, and in what sense.
If stationarity is defined as invariance under a group of isometries, then on a generic Riemannian manifold the isometry group is trivial, and the condition is vacuous.
If the definition is taken to mean that the covariance depends only on the geodesic distance, which is what we refer to as radiality, then Whittle--Matérn fields are not included.
Instead, we use the heat kernel to derive a local covariance expansion, and define a weaker property that we call local radiality.
We show that Whittle--Matérn fields locally behave as their Euclidean counterparts up to a curvature-dependent correction involving the scalar and Ricci curvature.
In particular, we demonstrate that on two-dimensional surfaces, anisotropic distortions of the field enter only at higher orders, explaining why Whittle--Matérn fields appear similar to their Euclidean counterparts.
\end{abstract}

\section{Introduction}

Gaussian random fields are widely used to model data indexed on various spatial domains because their probabilistic and statistical properties are completely characterized by the first two moments of the field. When working on Euclidean domains, two simplifying assumptions are often made: stationarity and isotropy.
a Gaussian random field (GRF) on $\R^d$ is called \emph{stationary} if its first two moments are invariant by translation, and \emph{isotropic} if they are invariant by rotation. A GRF on $\R^d$ with both properties has a \emph{radial} covariance function, i.e., a covariance function that depends only on the (Euclidean)  distance between the two points considered.
A standard example of such a field is the \emph{Mat\'ern} GRF on $\R^d$, which is a zero-mean GRF on $\R^d$ with correlation function
\begin{align}
    \label{eq:matern}
    C_{\mathrm{M}}(x,y)
	= \mathrm{Mat}_\nu(\kappa\|x-y\|_{\R^d}) , \quad x,y\in\R^d
\end{align}
with $\kappa>0$ and $\mathrm{Mat}_\nu$ being the Matérn correlation function with smoothness parameter $\nu>0$, i.e.,
\begin{equation}
	 \label{eq:matern_cor}
	\mathrm{Mat}_\nu(\rho) = \frac{2^{1-\nu}}{\Gamma(\nu)}\,
    \rho^{\nu}\,
    K_\nu\big(\rho\big), \quad \rho \ge 0,
\end{equation}
where $\Gamma$ is the Gamma function and $K_\nu$ is the modified Bessel function of the second kind. In particular, $\nu>0$ governs the smoothness of the field, $\kappa>0$ governs the correlation length of the field (which is of order $\kappa^{-1}$). Matérn GRFs are widely used in spatial statistics as they are flexible enough to capture both smoothness and correlation structure within a single model class \cite{Stein1999,Guttorp2006}.

As data are being increasingly collected on domains that are not flat (eg. the globe, an organ surface, or a manufactured part),
it is natural to ask for the analogue of Matérn GRFs in such settings. Since GRFs are characterized by their covariance function, a naive approach to generalize Matérn GRFs to other domains would be to simply replace the Euclidean distance function in $C_{\mathrm{M}}$ with a geometric notion of distance appropriate for the domain under consideration. 
However, simply replacing $\|x-y\|$ with, for instance, some geodesic distance when working on a surface, does not automatically result in a valid covariance function in the sense that the resulting function might not be positive semi-definite \cite{Gneiting2013}.

The construction that does transfer from the Euclidean setting to, say, manifolds, is based on the stochastic partial differential equation (SPDE) approach of Lindgren et al.~\cite{LRL11}, which relies on a result of Whittle~\cite{W63}. Indeed, for $\beta = \nu/2 + d/4 > d/4$, and 
\begin{equation*}
	\sigma^2(\nu) = \frac{\Gamma(\nu)}{\Gamma(\nu + d/2)(4\pi)^{d/2} \kappa^{2\nu}},
\end{equation*}
stationary solutions on $\R^d$ to the SPDE 
\begin{align}
    \label{eq:WM_SPDE}
    \sigma(\nu)(\kappa^2-\Delta)^{\beta} \mathcal{Z} = \mathcal{W},
\end{align}
where $\Delta$ is the Laplacian operator and $\mathcal{W}$ is a \emph{Gaussian white noise}, are Matérn GRFs with unit-variance i.e., with covariance (and correlation) function~\eqref{eq:matern}. Generalizing SPDE~\eqref{eq:WM_SPDE} to domains other than $\R^d$ can then be done by substituting the Laplacian operator (and Gaussian white noise) in~\eqref{eq:WM_SPDE} by counterparts defined on the domain of interest. 

\begin{figure}[htbp]
    \centering
    \begin{subfigure}[t]{0.32\textwidth}
        \centering
        \includegraphics[trim=0.0cm 2cm 1.0cm 0.5cm, clip, width=\textwidth]{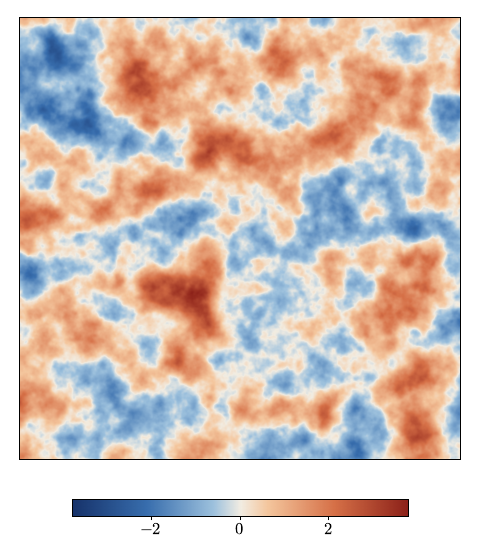}

        \caption{Section of two-dimensional plane.}
        \label{fig:panel_a}
    \end{subfigure}
    \hfill 
    \begin{subfigure}[t]{0.32\textwidth}
        \centering
        \includegraphics[trim=0cm 1.4cm 0cm 0.0cm, clip, width=\textwidth]{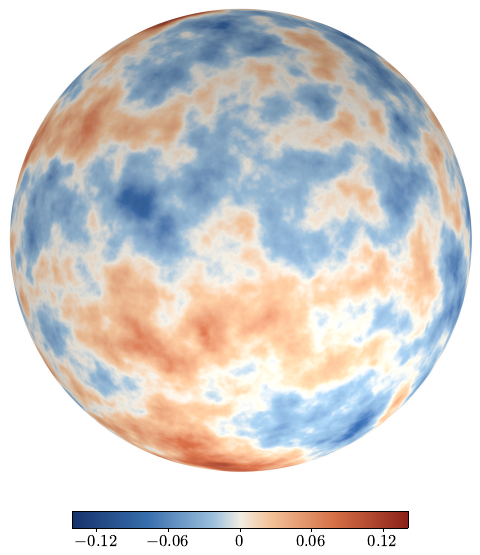}
        \caption{Sphere}
        \label{fig:panel_b}
    \end{subfigure}
    \hfill 
    \begin{subfigure}[t]{0.32\textwidth}
        \centering
        \includegraphics[trim=0cm 1.4cm 0cm 0.0cm, clip, width=\textwidth]{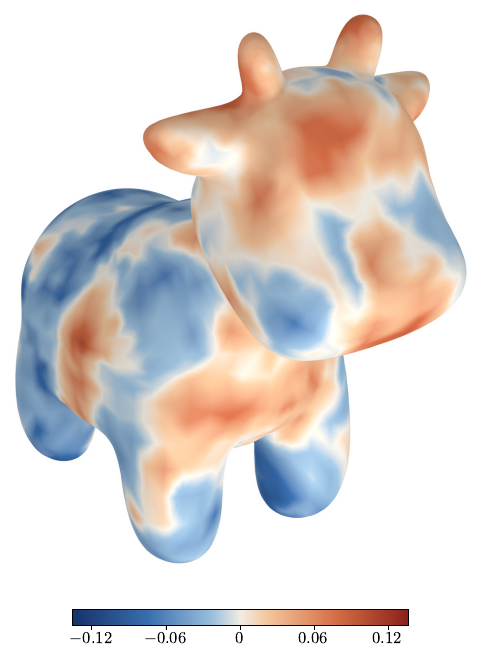}
        \caption{Cow}
        \label{fig:panel_c}
    \end{subfigure}
    \caption{Whittle--Matérn GRFs on three different domains. The first image is simulated by a Fourier series expansion and the others are simulated using the method in \cite{EJ1}. Note the similarity of the fields between the different domains.}
    \label{fig:allthesame}
\end{figure}

In this work, we focus on the case where the domain of interest is a closed surface, or more generally a closed (orientable)  and connected Riemannian manifold. A GRF on such Riemannian manifolds can be defined as the solution to the SPDE~\eqref{eq:WM_SPDE}, where $\Delta$ is taken to be the Laplace--Beltrami operator. These GRFs are called Whittle--Matérn GRFs and are thus defined without needing to specify an explicit covariance function.
We present in \Cref{fig:allthesame} examples of Whittle--Matérn GRFs computed on the plane and on various closed surfaces. 

At first glance, the fields in \Cref{fig:allthesame} look similar, as if the Matérn GRF on the plane were wrapped around the two surfaces. And beyond these samples, Whittle--Matérn GRFs on closed Riemannian manifold tend to \emph{look} stationary, with no visible preferred directions or local behaviour (see eg.  \cite{EJ1,Lang2023}). The aim of this work is to characterize whether indeed Whittle--Matérn GRFs on closed Riemannian manifolds share similar properties to Matérn GRFs on $\R^d$, and in particular whether or not stationarity, isotropy and radiality of the covariance function of the field carry in that transition. 
The short answer is that, except in very specific domains such as the sphere, these properties  do not survive and are affected by the geometry of the manifold. 
Further, we offer a possible replacement by studying the local behaviour of the covariance function and find that if two points are close together, their covariance \emph{mostly} depends only on the distance between them. 

\begin{figure}[htb!]
     \centering
     \begin{subfigure}[c]{0.3\textwidth}
         \centering
         \includegraphics[width=\textwidth]{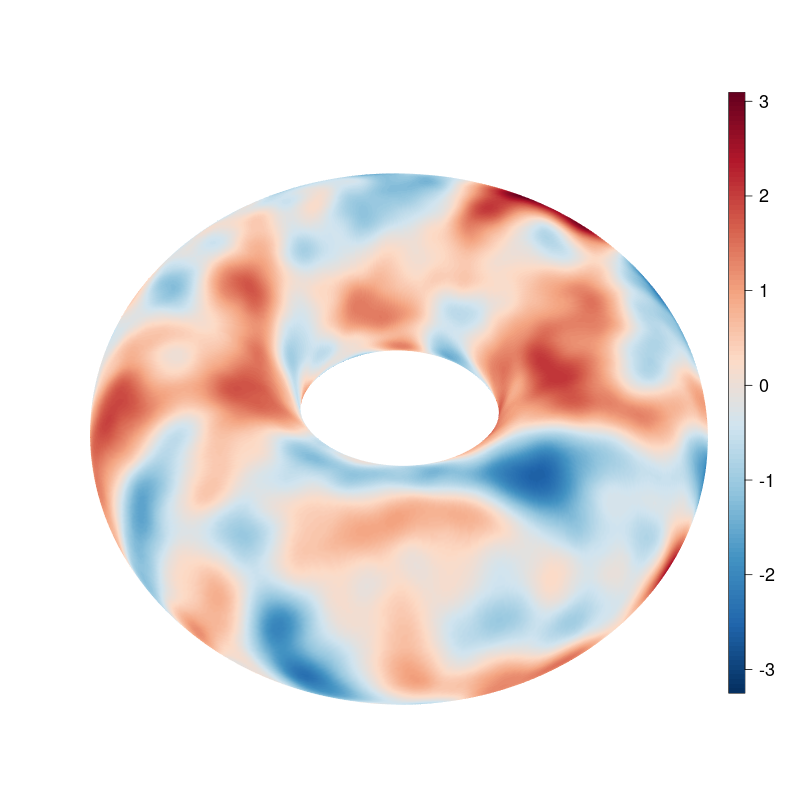}
         \caption{Sample of the Whittle--Matérn GRF.}
         \label{fig:torus_variance:a}
     \end{subfigure}%
     \hfill
     \begin{subfigure}[c]{0.3\textwidth}
         \centering
         \includegraphics[width=\textwidth]{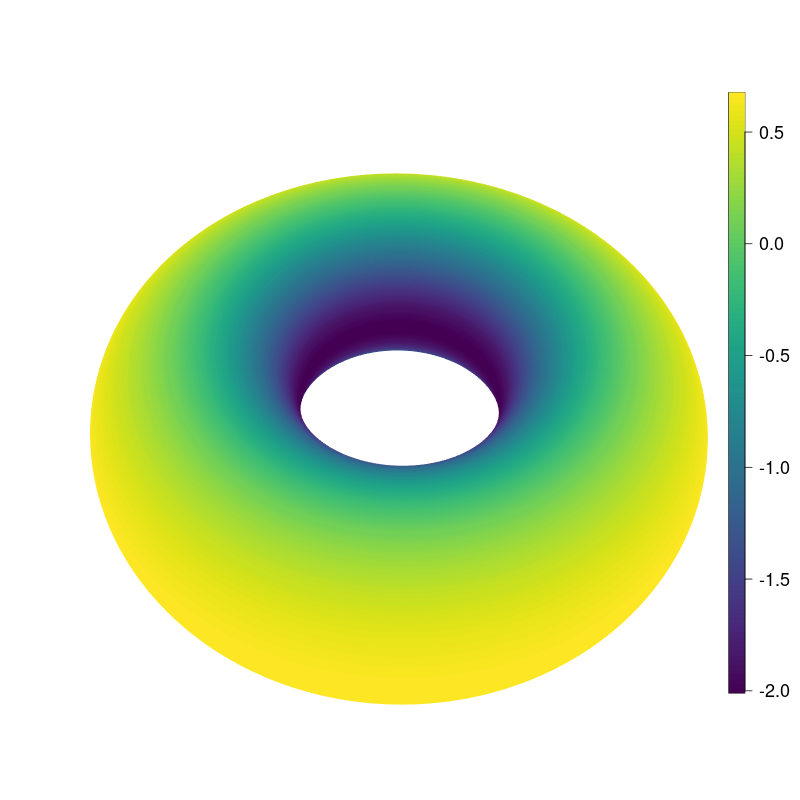}
         \caption{Scalar curvature field on the surface.}
         \label{fig:torus_variance:curv}
     \end{subfigure}%
     \hfill
     \begin{subfigure}[c]{0.3\textwidth}
         \centering
         \includegraphics[width=\textwidth]{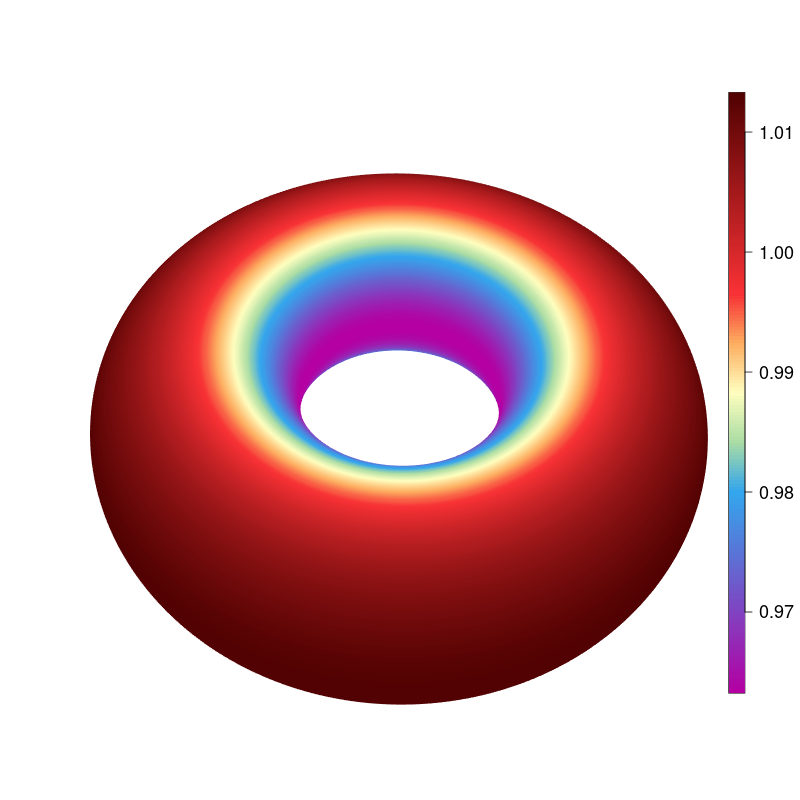}
         \caption{Pointwise variance of the Whittle--Matérn GRF.}
         \label{fig:torus_variance:b}
     \end{subfigure}
        \caption{Whittle--Matérn GRF on the torus (with $\kappa = 5$ and $\beta = 2$):
        the sample and marginal variances
         are computed using a finite element approximation  (cf. \Cref{sec:numerics} for details).}
        \label{fig:torus_variance}
\end{figure}

We note that if the notion of stationarity and isotropy have clear definitions on $\R^d$, their extension to arbitrary closed Riemannian manifolds is not trivial. It requires the existence of the notion of translations and rotations on the domain, or at least of a group of transformation mapping the domain to itself. If for the sphere, such a group can be defined (and corresponds to the group of rotations around the origin), it usually reduces to the identity map when considering arbitrary closed Riemannian manifolds. One could then settle for radiality, by replacing, in the radial Matérn covariance function~\eqref{eq:matern}, the Euclidean distance in the definition by the geodesic distance on the manifold. But as we will show in this work, even the marginal variance of a Whittle--Matérn field on a curved domain   varies with the local geometry, thus contradicting the premises of a radial covariance. As an illustration of this fact, we present in \Cref{fig:torus_variance} a numerical experiment in which the marginal variance of a Whittle--Matérn GRF on a two-dimensional embedded torus is represented (\Cref{fig:torus_variance:b}) thus showing clear non-stationary behaviour which seems to be linked to the (scalar) curvature of the surface (\Cref{fig:torus_variance:curv}).

Let us circle back to~\Cref{fig:allthesame}. 
To reconcile the apparent similarity between samples generated on the sphere (where stationarity, isotropy, and in fact radiality hold) and on the ``cow surface'', where even the notion of stationarity is vacuous, we introduce weaker notions of radiality. Under this framework, we allow the covariance function to behave as a function of geodesic distance at short range before departing from it at long range, with the crossover being governed by domain geometry. We formalize this short-range behaviour via a \emph{local covariance expansion} and refer to the property as \emph{local radiality}. We prove that Whittle--Matérn GRFs possess this property and that their covariance function can be locally approximated by the function $C_{\mathrm{loc}}$ given by
\begin{equation}
         \label{eq:local_conv_intro}
         C_{\mathrm{loc}}(x,y) = \mathrm{Mat}_\nu(\kappa~d_\mathsf{g}(x,y)) \left(1+ \dfrac{d_\mathsf{g}(x,y)^2}{12}\mathrm{Ric}(\theta_{x,y},\theta_{x,y})\right)+ \frac{\nu}{\kappa^2}\,\mathrm{Mat}_{\nu+1}(\kappa~d_\mathsf{g}(x,y))\,\dfrac{S(x)}{6},
\end{equation}
where $\mathrm{Mat}_\nu$ is the Matérn correlation function~\eqref{eq:matern_cor},  $d_\mathsf{g}(x,y)$ is the geodesic distance between $x$ and $y$, $\theta_{x,y}$ is a unit-norm tangent vector pointing from $x$ to $y$ (and rigorously defined through the exponential map). This local approximation of the covariance function of Whittle--Matérn GRFs, together with an evaluation of the associated approximation error, constitute one of the main contributions of this paper.
It shows how the curvature of the manifold, expressed through the Ricci curvature tensor $\mathrm{Ric}$ and the scalar curvature field $S(x)$\footnote{A brief description of these two measures of curvature are recalled in Appendix~\ref{appen:curvature}, but we refer the reader to the book by Lee \cite{Lee2019} for a background on curvature in particular and Riemannian geometry in general.}, distorts the radial Matérn correlation function.
In particular, setting $d_\mathsf{g}(x,y) = 0$, we obtain that
\begin{equation*}
     \Var[\cZ(x)]\approx C_{\mathrm{loc}}(x,x) = 1+ \nu S(x)/(6\kappa^2)
\end{equation*}
thus explaining the variance field observed in Figure \ref{fig:torus_variance} (b) since the scalar curvature $S$ of a torus is indeed negative on the interior of the torus, and positive on its exterior.

The study of the relationship between geometry and the stationarity properties of random fields has a long history. 
We mention in particular the early work by Yaglom \cite{yaglom1961second}, establishing the spectral theory of random fields homogeneous under a transitive group action. 
Recently, the monograph by Malyarenko \cite{Malyarenko2013} gave an in-depth  treatment on random fields on spaces with a group action. 
We also mention the papers by Azangulov et al. \cite{Azangulov2024StationaryI,Azangulov2024StationaryII}, which studied stationary fields on homogeneous spaces and Lie groups. 
Borovitskiy et al. \cite{Borovitskiy2020Matern} studied Matérn fields on Riemannian manifolds, and specifically, their generation, starting by approximated spectral representations of the covariance functions derived from the Whittle--Matérn SPDE. 
In particular, they raised the question of whether homogeneous manifolds are the only ones with constant marginal variance, and more specifically, how that variance depends on the geometry of the manifold.
Part of our work is motivated by this second question, which is addressed locally by the local covariance expansion.

The rest of the paper is organized as follows. In \Cref{sec:cov_wm} we express the covariance function of Whittle--Matérn GRFs through the heat kernel. In  \Cref{sec:invariance}, we formulate stationarity and isotropy as invariance under groups of transformations of the domain, show that requiring every invariant field to be radial forces two-point homogeneity and show that both notions fail to explain \Cref{fig:allthesame}. 
In \Cref{sec:local} we derive the local covariance approximation~\eqref{eq:local_conv_intro} using short and long-time heat kernel asymptotics, and provide point-wise error estimates before concluding with a definition of local radiality and related statistical consequences.
Finally, we present in \Cref{sec:numerics} numerical experiments that confirm the findings from the previous section.

\section{Whittle--Matérn GRFs on closed Riemannian manifolds}\label{sec:cov_wm}

\subsection{Second-order random field on a manifold}

Let $M$ be a closed, connected and orientable (smooth) Riemannian manifold of dimension $d \geq 2$ with metric $\mathsf{g}$.
We denote the corresponding geodesic distance function by $d_{\mathsf{g}}\colon M \times M \to \R_+$. 
The diameter of $M$, denoted by $\operatorname{diam}(M)$ is the supremum of all pairwise distances of all pairs of points.
We view a random field $\cZ$ on $M$ as a collection of random variables indexed by the points of the manifold, i.e., as a $\cF \otimes \cB(M)$-measurable function $\cZ\colon \Omega \times M \to \R$. 
Here $\cB(M)$ refers to the Borel $\sigma$-algebra on $M$, i.e., the $\sigma$-algebra consisting of all sets that are generated by open sets in $M$. 

A random field is said to be \emph{second-order} if, for all $x \in M$, the random variable $\cZ(x)$ has finite second moment.
 The mean function of $\cZ$ is given by  
\begin{align*}
    \mu(x) = \E[\cZ(x)] =\int_\Omega \cZ(x) \dd \P.
\end{align*}
If $\mu(x) = 0$ then $\cZ$ is \emph{centred}. 
The covariance function $C\colon M \times M \to \R$ is defined by
\begin{align*}
    C(x,y)  = \Cov(\cZ(x),\cZ(y)) =  \E[(\cZ(x) - \mu(x))(\cZ(y) - \mu(y))].
\end{align*}
Further, $\cZ$ is \emph{Gaussian} if for all $x_1,\ldots,x_n \in M$ and coefficients $a_1, \ldots, a_n \in \R$, the random variable $\sum_{i=1}^n a_i \cZ(x_i)$ is Gaussian, or equivalently if all its finite-dimensional distributions are Gaussian. Thus, a Gaussian random field (GRF) is fully determined by its mean and covariance functions. 

\subsection{Whittle--Matérn random fields on a manifold}
\label{sec:whm}
 Throughout this work we denote by  $\Delta$ the Laplace--Beltrami operator on $M$.
Classical results from spectral theory ensure that $-\Delta$ has eigenvalues $0=\lambda_0\le\lambda_1\le\cdots$ with corresponding eigenfunctions $e_0,e_1,\ldots$. 
These form an orthonormal basis of the space of square-integrable functions on the manifold (cf. eg. \cite[Chapter 4]{lablee2015spectral}). This basis can be used to write solutions of the Whittle--Matérn SPDE~\eqref{eq:WM_SPDE} presented in the Introduction as
\begin{equation}\label{eq:wm_spectral}
	\cZ = \sum_{k\in\N_0} \gamma_{\nu}(\lambda_k)~W_k~e_k 
\end{equation}
where $\lbrace W_k\rbrace_{k\in\N_0}$ is a sequence of independent standard Gaussian random variables and $\gamma_{\nu}$ is the function defined by
\begin{equation*}
	\gamma_{\nu}(\lambda) = \sigma(\nu)^{-1}(\kappa^2 + \lambda)^{-\beta} =\frac{\Gamma(\nu + d/2)^{1/2}(4\pi)^{d/4} \kappa^{\nu}}{\Gamma(\nu)^{1/2}} (\kappa^2 + \lambda)^{-(\nu+d/2)/2}, \quad \lambda\ge 0.
\end{equation*}
Consequently, the covariance function of Whittle--Matérn GRFs can be expressed as
\begin{equation}\label{eq:cov_spectral}
	C(x,y) = \sum_{k\in\N_0} \gamma_\nu(\lambda_k)^2~e_k(x)e_k(y), \quad x,y \in M.
\end{equation}
An alternative expression of the covariance function $C$ is obtained by noting that, for any $\lambda\ge 0$,
\begin{align}\label{eq:gamma_zeta}
		\gamma_{\nu}(\lambda)^2
		&=\int_{0}^{\infty} e^{-\tau \lambda}\zeta_{\nu}(\tau) \dd\tau,
\end{align}
where $\zeta_{\nu}$ is the function defined by
\begin{equation}\label{eq:zeta_def}
	\zeta_{\nu}(\tau) = \frac{(4\pi)^{d/2}\kappa^{2\nu}}{\Gamma(\nu)}\tau^{\nu+d/2-1}e^{-\kappa^2 \tau}, \quad \tau\ge 0.
\end{equation}
Substituting~\eqref{eq:zeta_def} into~\eqref{eq:cov_spectral}, and exchanging sum and integral, then gives
\begin{align}\label{eq:decoupling}
	C(x,y)&= \int_0^\infty \zeta_{\nu}(\tau)H(x,y;\tau)\dd\tau , 
\end{align}
where $H$ is the Heat kernel on $M$ \cite{grigoryan2009heat}, defined, for $\tau>0$, as
\begin{equation}\label{eq:heat_spect}
	H(x,y;\tau)
		=\sum_{k\in\N_0}e^{-\tau \lambda_k} e_k(x)e_k(y), \quad x,y\in M.
\end{equation}

\begin{remark}\label{rem:cm_Bernstein}
	The link drawn between the functions $\gamma_{\nu}^2$ and $\zeta_\nu$ in~\eqref{eq:gamma_zeta} is a consequence of the complete monotonicity of $\gamma_\nu$ and of the Bernstein--Widder theorem \cite{Bernstein1929} which ensure the existence of a non-negative Borel measure $\mu$ on $[0,\infty)$ such that 
	\begin{align}
		\label{eq:subordination_measure}
		\gamma_{\nu}^2(\lambda) = \int_0^\infty e^{-\tau\lambda}\,\mu(\dd \tau).
	\end{align}
	The function $\zeta_\nu$ then corresponds to the density of the measure $\mu$ above, with respect to the Lebesgue measure.
\end{remark}


The identity \eqref{eq:decoupling} is the main tool used in the paper. It expresses the covariance Whittle--Matérn GRFs as a weighted average of heat kernels, thus separating its analysis into two ingredients: the heat kernel $H$ which carries all the geometry and is shared by every field in the class, and the weighting function $\zeta_\nu$ which carries all the field-specific information \emph{and does not depend on the domain}.
In other words, questions about the geometry of a covariance function become questions about the geometry of the heat kernel.
In the following, we focus on the more concrete case of Whittle--Matérn field, but remark that many of the results here can be expressed also abstractly in terms of $\zeta_\nu$, thus opening the way to the  analysis of the covariance of GRFs expressed as 
\begin{align}\label{eq:model}
    \mathcal{Z}=\sum_{k\in\N_0} \gamma(\lambda_k)~W_k~e_k ,
\end{align}
for some $\lbrace W_k\rbrace_{k\in\N_0}$ sequence of independent standard Gaussian variables, and some completely monotone function $\gamma$ on $[0,\infty)$ such that $\vert \gamma(\lambda)\vert =\mathcal{O}_{\lambda \to\infty}(\lambda^{-\beta})$ with $\beta>d/4$ (cf. \Cref{rem:cm_Bernstein} and \cite{Lang2023} for the definition of such fields).

We conclude this section with a property drawing a link between the expression~\eqref{eq:decoupling} of Whittle--Matérn covariances, and the Matérn covariance function $\mathrm{Mat}$. Indeed, for $\tau>0$, let $\Hf(\cdot ; \tau)$ be given by
	\begin{equation}\label{eq:heat_rd}
		\Hf(\rho ; \tau)=  (4\pi\tau)^{-d/2}\exp\left(-\frac{\rho^2}{4\tau}\right),\quad \rho \ge 0,
	\end{equation}
Then, a direct computation shows that, for any $\rho\ge 0$,
\begin{equation}\label{eq:mat_heat}
	\int_0^\infty \zeta_{\nu}(\tau)\Hf(\rho;\tau)\dd\tau = \mathrm{Mat}_\nu(\kappa\rho)
\end{equation}
This means in particular that if we substitute in~\eqref{eq:decoupling} the heat kernel $H$ by the heat kernel $H_{\R^d}$ associated to the heat equation on $\R^d$, i.e., by $H_{\R^d}(x,y;\tau) = \Hf(\Vert x-y\Vert_{\R^d}; \tau)$, we retrieve that $C$ is the covariance of a Matérn GRF (cf.~\eqref{eq:matern}). In particular, we retrieve that with the geometry (induced from the heat kernel) of $\R^d$, Whittle--Matérn GRFs are Matérn GRFs.

\section{Invariance and its consequences}
\label{sec:invariance}

\subsection{Redefining stationarity and isotropy}

To generalize the notion of stationarity to the Riemannian manifold, we view translations as a particular case of isometry on $\R^d$, i.e., a map from $\R^d$ onto itself which preserves the Euclidean distance. Moving to the manifold setting, an \emph{isometry} of $M$ is a diffeomorphism $F\colon M\to M$ such that the pullback metric $F^*\mathsf{g}$ satisfies $F^*\mathsf{g}=\mathsf{g}$. 
As defined, isometries now preserve the geodesic distance.
We write $\operatorname{Isom}(M)$ for set of all isometries of $M$.
It is a group under composition, since the identity is an isometry, a composition of isometries is an isometry, and the inverse of a bijective isometry is an isometry.

We now define invariance of a process under a group action. 
A group action of a group $G$ on $M$ is a mapping from $G \times M$ to $M$, which we denote by $g \cdot x$, where $g \in G$ and $x \in M$. 
We say that $G$ acts on $M$ by isometries if $d_\mathsf{g}(g \cdot x_1,g \cdot x_2) = d_\mathsf{g}(x_1,x_2)$ for all $g \in G$ and $x_1,x_2 \in M$.
\begin{definition}[Weak $G$-invariance]
    \label{def:G-invariance}
    Let $G$ be a group acting on $M$ by isometries. A second-order random field $\cZ$ on $M$ is
    \emph{$G$-invariant} if its mean function $\mu$ and covariance function $C$ satisfy, for any $g\in G$,
	\begin{enumerate}
            \item $\mu(x) = \mu(g\cdot x)$, for all $x\in M$
            \item $C(x,y) = C(g \cdot x, g\cdot y)$, for all $x,y\in M$
    \end{enumerate} 
\end{definition}
\Cref{def:G-invariance} is the analogue of weak stationarity  $\R^d$.
Strong $G$-invariance, that is, invariance of all finite-dimensional distributions, implies \Cref{def:G-invariance}, whereas the converse only is true in the Gaussian case.

Let us introduce the notion of $G$-\emph{orbits}. A $G$-orbit in $M$ is a set $\cO_{x}$ defined for a fixed $x\in M$ as
\begin{align*}
    \cO_{x}= \{g\cdot x: g \in G\}.
\end{align*}
We say that the action of $G$ is \emph{transitive} on $M$ 
if, for any $x,y\in M$, $y\in\mathcal{O}_x$, meaning that any element of $M$  can be sent to any other element of $M$ using one of the element of the group. 
Similarly, if we define the action of $G$ on $M\times M$ through the relation $g\cdot(x,y)=(g\cdot x, g\cdot y)$, for any $g\in G$ and $(x,y)\in M\times M$, then a $G$-orbit in $M\times M$ corresponds to a set $\cO_{(x,y)}$ defined for a fixed pair $(x,y)\in M\times M$ as
\begin{align*}
    \cO_{(x,y)}= \{g\cdot (x,y): g \in G\}=\{ (g\cdot x,g\cdot y): g \in G\}.
\end{align*}
Note in particular that, since $G$ acts on $M$ isometries, the  $G$-orbits $\cO_{(x,y)}$ in $M\times M$ are contained in level sets of the geodesic distance, i.e., $d_\mathsf{g}$ is constant on $\cO_{(x,y)}$, taking in particular the value $d_\mathsf{g}(x,y)$. 

These two notions of orbits allow one to detail the consequences of $G$-invariance on the mean and covariance functions of a random field.
Indeed, if $G$ is a group acting on $M$ by isometries, and $\cZ$  a second-order $G$-invariant random field with mean function $\mu$ and covariance function $C$, then the definition of \Cref{def:G-invariance} directly implies that $\mu$ and the marginal variance $M \ni x \mapsto C(x,x)$ are constant on $G$-orbits in $M$. In particular, if the action of $G$ is transitive on $M$, both functions are constant on $M$. As for the covariance function $C$, the definition implies that it is constant on $G$-orbits in $M\times M$.

    Let us now circle back to Whittle--Matérn GRFs.

     \begin{proposition}\label{prop:wm_invar}
      Whittle--Matérn GRFs on $M$ are $G$-invariant for any group $G$ acting on $M$ by isometries.
    \end{proposition}

\begin{proof}
	 Let $g$ be an isometry of $M$. Then in particular, $g$ commutes with $\Delta$, meaning that for any eigenfunction $e_k$ of $-\Delta$,
	 \begin{equation}
		-\dlb (e_k\circ g) = (-\dlb e_k)\circ g 
		= (\lambda_k e_k)\circ g=\lambda_k (e_k\circ g).
	 \end{equation}
	 Hence, $(e_k\circ g)$ is also an eigenfunction of $-\dlb$, with the same eigenvalue $\lambda_k$. Hence the isometry preserves the eigenspaces $E_{\lambda_k} = \text{span}\lbrace e_j : j\in\N_0~\text{and}~\lambda_j=\lambda_k\rbrace$.
	 
	 Let $\tilde{\lambda}_0<\tilde{\lambda}_1 < \dots$ denote the distinct eigenvalues of $-\Delta$, and set $I_j = \lbrace k\in\N_0 : \lambda_k = \tilde{\lambda}_j\rbrace$. We note that since $g$ preserves the Riemannian volume form, and by application of the change of variable formula \cite[Proposition 16.6(d)]{Lee2012}, isometries also preserve the $L^2(M)$ inner product, thus giving for any $k\neq l \in I_j$,
	 \begin{equation*}
		\ipm{e_k\circ g}{e_l\circ g} = \ipm{e_k}{e_l} =\delta_{kl}.
	 \end{equation*}
	 In turn, this implies that both $\lbrace e_k\rbrace_{k\in I_j}$ and $\lbrace e_k\circ g\rbrace_{k\in I_j}$  are  orthonormal bases of the eigenspace $E_{\tilde{\lambda}_j}$. 

	 Finally, starting from the expansion~\eqref{eq:wm_spectral} of a Whittle--Matérn GRF $\cZ$ on $M$, we can write
	 \begin{equation*}
		\cZ\circ g = \sum_{k\in\N_0} \gamma_{\nu}(\lambda_k) W_k e_k\circ g 
		= \sum_{j\in\N_0} \gamma_{\nu}(\tilde\lambda_j) \sum_{k\in I_j} W_k~e_k\circ g,
	 \end{equation*}
	 for some $\lbrace W_k\rbrace_{k\in\N_0}$ sequence of i.i.d. standard Gaussian variables.
	 Since $ \sum_{k\in I_j} W_k~e_k\circ g \in E_{\tilde{\lambda}_j}$, we can rewrite, through an orthonormal change-of-basis, in the basis $\lbrace e_k\rbrace_{k\in I_j}$ with coordinates $\tilde{W}_k,~{k\in I_j}$ satisfying $[\tilde{W}_k]_{k\in I_j}=V[W_k]_{k\in I_j}$ for some orthogonal matrix $V$. This in turn implies that, since  $[W_k]_{k\in I_j}$ is a vector of i.i.d. standard Gaussian variables, so is $[\tilde{W}_k]_{k\in I_j}$, thus giving
	  \begin{equation*}
		\cZ\circ g
		= \sum_{j\in\N_0} \gamma_{\nu}(\tilde\lambda_j) \sum_{k\in I_j} \tilde{W}_k~e_k 
		=\sum_{k\in\N_0} \gamma_{\nu}(\lambda_k)\tilde{W}_k~e_k, 
	 \end{equation*}
	 where $\lbrace \tilde{W}_k\rbrace_{k\in\N_0}$ are i.i.d. standard Gaussian variables. This allows us to conclude that $\cZ$ and $\cZ\circ g$ have the same distribution, and therefore in particular the same first-two moments, thus proving $G$-invariance of~$\cZ$.
\end{proof}

	Hence, Whittle--Matérn GRFs on closed Riemannian manifolds being $G$-invariant, one can consider in some sense that the notions of stationarity and isotropy do carry over when moving from $\R^d$ to closed Riemannian manifolds. But this transition relies on the existence of a group $G$ acting on $M$ by isometries, through which these notions are redefined. 
	For instance, if $M$ is the $n$-sphere, the isometry group is the $G = SO(d+1)$ the special orthogonal group in dimension $(d+1)$. In the case $d=2$, $SO(3)$ corresponds to the set of all (orientation-preserving) rotations around the centre of the $2$-sphere, thus allowing us to conclude Whittle--Matérn GRFs on the $2$-sphere are indeed isotropic, i.e., $G$-invariant for a group $G=SO(3)$ of rotations. 
	
	If we now move on to consider a generic connected closed Riemannian manifolds $M$, the largest  candidate for a group acting on $M$ by isometries is the group $\operatorname{Isom}(M)$ of all bijective isometries of $M$ (under function composition). By the Myers--Steenrod Theorem, $\operatorname{Isom}(M)$ is a {compact} Lie group since $M$ is compact. 
	Unfortunately, $\operatorname{Isom}(M)$ is, in general, trivial, i.e. it consists only of the identity element \cite{Mounoud2014}. 
	Then, the notion $G$-invariance in the sense of \Cref{def:G-invariance} {becomes} vacuous, since \emph{any} random field is, in fact, invariant under the identity mapping (the orbits being trivial as they consist of isolated points). This is  unsatisfactory, as it does not explain which specific property or characteristic, shared by the Whittle--Matérn GRFs on $2$-sphere and on the cow surface in  \Cref{fig:allthesame}, would explain their apparent similarity. In the next section, we investigate whether radiality of the covariance could be this property.

	\subsection{Redefining radiality}

	Generalizing the notion of radiality to generic connected closed Riemannian manifolds is quite straightfoward, and consists in substituting the Euclidean distance for the geodesic distance in the definition of a radial covariance seen in the introduction.

	\begin{definition}[Radiality]
    \label{def:radial}
    A second-order random field $\cZ$ on $M$, with covariance function $C$, is \emph{radial} if there exists some $f\colon[0,\operatorname{diam}M]\to\R$ such that, for all $x,y\in M$,
    \begin{align*}
        C(x,y) = f(d_\mathsf{g}(x,y)).
    \end{align*} 
	\end{definition}

	We remark that \Cref{def:radial} does not rely on the existence of a group acting on $M$ by isometries, thus fixing in part the problem encountered at the end of the previous subsection. Besides,
	in some instances, radiality can imply invariance of some properties of the GRFs under some actions. For instance, if we consider once again $M=\IS^2$ to be the $2$-sphere, then any zero-mean GRF on $M$ with a radial covariance satisfies, for any $x,y\in \IS^2$, and $R \in \operatorname{SO}(3)$,
	\begin{align*}
		C(Rx,Ry) = f(d_{\IS^2}(Rx,Ry)) = f(d_{\IS^2}(x,y)) = C(x,y),
	\end{align*}
	thus showing that such fields are $\operatorname{SO}(3)$-invariant (and therefore isotropic in the ``classical'' sense). This observation can be generalized, as shown in the next proposition, whose proof is postponed to the appendix.

	\begin{lemma}[Radiality and Invariance]
    \label{lem:rad_invar}
	Radial zero-mean second-order random fields on $M$ are $G$-invariant for any group $G$ acting on $M$ by isometries. 
	
	Conversely, let  $G$ be a group acting on $M$ by isometries.
	If, for any $r\in [0,\operatorname{diam}M]$, the action of $G$ is transitive on the level sets $\Sigma_r = \{(x,y)\in M\times M: d_\mathsf{g}(x,y) = r\}$  (i.e., if for any $(x,y), (x',y') \in \Sigma_r$, there exists some $g\in {G}$ such that $g\cdot(x,y) = (x',y')$), then any $G$-invariant zero-mean second-order random field is also radial.

    \end{lemma}

	 \begin{proof}
		The first implication is proven as in the example on the $2$-sphere presented before \Cref{lem:rad_invar}, using the fact that isometries preserve the geodesic distance.

		As for the second implication,
		we note that, by the transitivity assumption, we have for any $r\in[0,\operatorname{diam}(M)]$, and any $(x,y), (x',y') \in \Sigma_r$,  $(x',y') \in \mathcal{O}_{(x,y)}$. And since the covariance $C$ of a $G$-invariant random field is constant on $G$-orbits in $M\times M$ (cf. \Cref{def:G-invariance}), we can conclude that $C(x',y')=C(x,y)$ for any $(x,y), (x',y') \in \Sigma_r$, i.e., $C$ is constant on $\Sigma_r$: we denote by $f(r)$ this constant value, thus concluding the proof since for any $x,y\in M$,   $(x,y)\in\Sigma_{d_\mathsf{g}(x,y)}$. 
	 \end{proof}

	If $G$-invariance can be seen as the counterpart of the notions of stationarity or isotropy for random fields on a manifold, \Cref{lem:rad_invar} provides a link between $G$-invariance and radiality. Indeed, assuming that the action of $G$ is transitive on the level sets of the geodesic distance function, then the covariance of $G$-invariant random fields is radial.
     This assumption is far stronger than mere transitivity on $M$ (while implying it when considering the level set $\Sigma_0$): it implies that every \emph{pair} of points separated by a fixed geodesic length can be sent to \emph{any} other such pair. 
     Spaces admitting a group with this property are called \emph{two-point homogeneous}. 
     Such spaces are quite uncommon, but include the Euclidean spaces $\R^d$ (for which $G$ corresponds to the group of roto-translations of $\R^d$).
	 
	 As for compact and connected two-point homogeneous spaces, they necessarily are either  $d$-dimensional spheres (for which $G$ corresponds to the special orthogonal group $SO(d+1)$), or projective spaces over $\R$, $\C$, $\amsmathbb{H}$ and $\amsmathbb{O}$ \cite{Wang1952}. Hence, following \Cref{prop:wm_invar} and \Cref{lem:rad_invar}, Whittle--Matérn GRFs defined on any of these spaces will be radial.
     	In particular, from this point of view, the sphere is not an intermediate case between $\R^d$ and a general manifold $M$, as claimed in for instance Jansson et al. \cite{JKL22}, but falls on the same side of this restriction as $\R^d$ does.
        It lies on the same side of the dividing line as $\R^d$ and has in some sense more in common with the Euclidean case than the general Riemannian setting. See Appendix \ref{app:cases} for an in-depth look of these notions on Euclidean space, the sphere, and homogeneous spaces.

		The next proposition shows that two-point homogeneity is a minimal assumption to have if one wants to put an equivalence between $G$-invariance and radiality. 

	 \begin{proposition}[Radiality forces two-point homogeneity]
    \label{prop:two-point}
    Let $G$ be a compact subgroup of $\operatorname{Isom}(M)$ acting continuously on $M$.
    Then every second-order $G$-invariant random field on $M$ is radial if and only if $G$ acts transitively on the level sets $\Sigma_r$, that is, if and only if $M$ is two-point homogeneous.
    In that case $M$ is isometric, up to a constant scaling of the metric, to a round sphere, to a real, complex or quaternionic projective space with its standard metric, or to the Cayley plane.
\end{proposition}

The direction from transitivity to radiality is the second part of \Cref{lem:rad_invar}.
	The converse is proved in Appendix \ref{app:inv_proofs}.

	A direct consequence of radiality is that the marginal variance is constant.
	This observation allows us to conclude that radiality is an unsatisfactory explanation of numerical experiment presented in~\Cref{fig:torus_variance}, in which we computed the marginal variance of a Whittle--Matérn GRF defined on an embedded torus (cf. \Cref{sec:exp_torus} for implementation details).
	We see in \Cref{fig:torus_variance:b} that the variance varies across the surface, and is the largest on the outer equator and the smallest on the inner one, thus ruling out the random field is radial. 
 However, we  also note that the deviation from constant marginal variance is not enormous, and \Cref{fig:torus_variance:a} indicates that samples are similar to their Euclidean counterparts.
 This suggests asking how far the covariance is from being a function of the geodesic distance, rather than whether it is one.
We now show in the next section that the Whittle--Mat\'ern covariance is a function of the geodesic distance and a curvature-dependent correction. 
	\Cref{sec:local_radiality} makes this precise and calls the resulting property local radiality.

\section{Local behaviour of the covariance}\label{sec:local}

As the notions of invariance and radiality do not seem by themselves to characterize why Matérn GRFs on $\R^d$ and Whittle--Matérn GRFs on closed connected Riemannian manifolds seem so similar, we move on to a more local approach. The idea is the following: can Whittle--Matérn GRFs on manifolds behave at least locally like Matérn GRFs on $\R^d$? As hinted in the introduction, the answer is yes, as formalized by the next theorem which relies on the following assumption made on the manifold $M$.

\begin{assum}\label{assum:flat}
	Let $S$ denote the scalar curvature of $M$ and $\Ric$ its Ricci curvature. Considering $\Vert S\Vert_\infty = \sup_{x\in M} \vert S(x)\vert$ and 
	$\Vert \Ric\Vert_\infty = \sup_{x\in M} \vert \sup_{\theta_x \in T_x M} \frac{\Ric(\theta_x,\theta_x)}{\g(\theta_x,\theta_x)}\vert$, we assume that 
	\begin{equation}
		\Vert S\Vert_\infty + \Vert \Ric\Vert_\infty >0.
	\end{equation}
\end{assum}

\Cref{assum:flat} can be simplified to assuming that $\Vert \Ric\Vert_\infty >0$, i.e. that the manifold $M$ is not (Ricci-)flat. The converse is discussed in \Cref{rem:limit_cases} and would include in particular the limit case $d=1$ since the only closed connected 1-dimensional manifold is the circle (up to a homeomorphism), which is Ricci-flat. We now state our main result.

\begin{theorem}[Main result]\label{prop:cov_error}
	Let $M$ be a closed, connected orientable manifold of dimension $d\ge 2$ satisfying \Cref{assum:flat}.
	
	 Let $C$ be the covariance function of a Whittle--Matérn GRF on $M$ (with parameters $\kappa>0$ and $\nu>0$), and for any fixed $x\in M$ and $\theta_x \in T_x M$  unit-norm tangent vector, define $\Cloc(\cdot \mid x,\theta_x)$ to be the function
		\begin{align}\label{eq:def_cloc}
         \Cloc(\rho \mid x,\theta_x)=  \left(1+ \rho^2\dfrac{\mathrm{Ric}(\theta_x,\theta_x)}{12\kappa^2}\right)\Mat_{\nu}( \rho) + \dfrac{\nu S(x)}{6\kappa^2}\Mat_{\nu+1}(\rho), \quad \rho \ge 0
     \end{align}
	  where $\mathrm{Ric}$ is the Ricci curvature tensor of the manifold, $S$ its scalar curvature.
      

	 Let $r_0 =\inj/4$, $\alpha_\nu =2(\nu + (d+1)/2)$, and $T= 6/(\Vert S\Vert_{\infty}+\Vert\mathrm{Ric}\Vert_{\infty})$. Assuming that $\kappa > \sqrt{\alpha_\nu/T}$, there exist constants $K(r_0,\nu,x)>0$ (depending on  $r_0,\nu$ and $x$ and on the geometry of $M$) and $C(\nu)>0$ (depending on $\nu$) such that for any $x\in M$, and any $y\in M$ such that $\dg(x,y)<r_0$,
     \begin{align*}
        \vert C(x,y)-\Cloc(\kappa\dg(x,y)\mid  x, \theta_{x,y})\vert \quad\quad& \\
	\le K(r_0,\nu,x)~(\kappa\sqrt{T})^{-3}\bigg[& (\kappa\dg(x,y))^3~\Mat_{\nu}\left(\kappa d_\mathsf{g}(x,y)\right) 
	+(\kappa\dg(x,y))~\Mat_{\nu+1}\left(\kappa d_\mathsf{g}(x,y)\right)\\
	&+  (\kappa\sqrt{T})^{-1}\bigg(
		\Mat_{\nu+2}\left(\frac{\kappa d_\mathsf{g}(x,y)}{2}\right) 
	+C(\nu)\bigg)
	\bigg].
     \end{align*}
	 where $\theta_{x,y} = \exp_x^{-1}(y)/\dg(x,y) \in T_xM$ is a unit-norm tangent vector defined from (the inverse of) the exponential map $\exp_x$ of $M$ at the point $x$.
\end{theorem}

The proof of this result detailed in the remainder of this section.
This result shows that, around each point $x\in M$, the covariance function of Whittle--Matérn GRFs on closed connected Riemannian manifolds can be locally approximated by a non-radial function  $\Cloc$.
The approximation error is expressed in terms of the factor $\kappa\sqrt T = \kappa\sqrt{6/(\Vert S\Vert_\infty+\Vert\Ric\Vert_\infty)}$, where we recall that $\kappa^{-1}$ corresponds (up to a dimensionless factor) to a correlation length and the scalar and Ricci curvatures have the dimension of the inverse-square of a length. 
Hence, the factor $\kappa\sqrt{T}$ is dimensionless. Moreover, the regime in which $\kappa\sqrt{T}$ is large, and hence the approximation error is small, is the regime in which the correlation length of the field is at most of the order of $(\Vert S\Vert_{\infty}+\Vert\mathrm{Ric}\Vert_{\infty})^{-1/2}$, the length scale beyond which the curvature of the manifold becomes noticeable.

The error estimate in \Cref{prop:cov_error} can be further simplified using the fact that the factors of the form $\rho^n\Mat_\nu(\rho)$ can be bounded uniformly in $\rho$ (cf. proof in \Cref{app:heat-proofs}).

\begin{corollary}\label{cor:cov_error}
	Under the same notations and assumptions as \Cref{prop:cov_error}, we have the bound
	     \begin{align*}
        \vert C(x,y)-\Cloc(\kappa\dg(x,y)\mid  x, \theta_{x,y})\vert 
		\le \tilde K(r_0,\nu,x)~(\kappa\sqrt{T})^{-3}
     \end{align*}
	 for some constant $\tilde K(r_0,\nu,x)$ depending on $r_0$, $\nu$, $x$ and on the geometry of $M$. 
\end{corollary}

 It is important to remark that $\Cloc$ is not a covariance function, it is only a local approximation of the true covariance with error given by \Cref{prop:cov_error}.
It might not be positive semi-definite, but its purpose is not to serve as a covariance function, but to describe the local behaviour of the field. 

In the remainder of this section, we introduce tools to prove the error bound claimed in \Cref{prop:cov_error}, provide the proof, and draw a few conclusions on Whittle--Matérn GRFs based on this result, along with a definition of local radiality.

\subsection{Heat kernel expansions}

We present here few results about heat kernel expansions, the main tool used to prove \Cref{prop:cov_error}. We already provided a first expression of the heat kernel $H(x,y;\tau)$ in~\eqref{eq:heat_spect}, which was valid for any $x,y\in M$ and $\tau >0$. Truncating this expression at some order $N\in\N_0$ then yields a finite series $\Hlt_N(x,y;\tau)$ approximating the true heat kernel:
\begin{equation*}
	\Hlt_N(x,y;\tau) =\dfrac{1}{\mathrm{vol}(M)} + \sum_{i=1}^N e^{-\lambda_i\tau}e_i(x)e_i(y),
	\quad x,y\in M, \tau >0,
\end{equation*}
and we have used the fact that the first term of the series is obtained by the identity $\lambda_0=0$ and $e_0(\cdot)~=~\mathrm{vol}(M)^{-1/2}$ (since $M$ is closed, connected and {orientable}).
Obviously, this expansion requires knowledge of the eigensystem which, more often than not, is not readily available. Nonetheless, the approximation is very accurate for large values of $\tau$.

\begin{lemma} \label{lem:longtime}
    Let $T>0$. Then, for every $\tau \geq T$, every $x,y\in M$ and every $N \in \mathbb{N}_0$, 
    \begin{align*} \left| H(x,y;\tau) - \Hlt_N(x,y;\tau) \right| \leq K_{\mathrm{Spect}}~ T^{-d/2} e^{-\lambda_{N+1}(\tau-T/2)},
    \end{align*} 
    for some constant $K_{\mathrm{Spect}}$ which depends upon the geometry of $M$.
\end{lemma}

The proof of this result is given in {Appendix}~\ref{app:heat-proofs}. With the trivial choice $N=0$, we obtain, for any $\tau \ge T>0$, and $x,y\in M$,  the following error estimate:
\begin{equation}\label{eq:err_Hspect}
	\left| H(x,y;\tau) - \dfrac{1}{\mathrm{vol}(M)} \right| \leq K_{\mathrm{Spect}}~ e^{-\lambda_1 (\tau-T/2)},
\end{equation}
where $\lambda_1 >0$ for connected and compact Riemannian manifolds, and corresponds to the spectral gap of the Laplace--Beltrami operator. 

Conversely, if we restrict our attention to approximations of the heat kernel that are valid for small values of $\tau$, a common approach consists in considering an ansatz of the form \cite{berline2003heat,hsu2002stochastic}:
\begin{equation}\label{eq:ansatz}
     \Hst(x,y;\tau) = \Hf\left(d_\mathsf{g}(x,y); \tau\right)~\sum_{j=0}^\infty \tau^j u_j(x,y), \quad x,y \in M, \tau >0.
\end{equation}
where $\Hf$ is the heat kernel on $\R^d$ (cf.~\eqref{eq:heat_rd}).
To concretely fix ideas with the aim to approximate the heat kernel, we shall be working within a small compact neighbourhood of each point $x\in M$ to ensure that possible issues relating to the cut-locus (or more generally conjugate points) of the manifold may be ignored. 

Let  $r_0 < \inj/4$ and consider $x\in M$ and $y\in M$ such that $\dg(x,y)<r_0$. 
Write $\varsigma(x,y) = d_\mathsf{g}^2(x,y)/2$.
To derive the coefficients $u_j(x,y)$ in the ansatz~\eqref{eq:ansatz}, we substitute the parametrix back into the heat equation $(\partial_\tau  - \Delta_y)H(x,y;\tau) = 0$. 
This provides a recursion of PDEs that can be solved to compute the coefficients $u_j$: 
\begin{gather}
    2\mathsf{g}(\nabla_y\varsigma,\nabla_y u_0) + (\Delta_y\varsigma-d)u_0=0,\quad u_0(x,x)=1,\label{eq:u_0 eqn}\\
    2\mathsf{g}(\nabla_y\varsigma ,\nabla_y u_j) + (\Delta_y\varsigma-d+2j)u_j = 2\Delta_yu_{j-1},\quad j\geq 1.\label{eq:u_i eqn}
\end{gather}
Note that since $H$ is symmetric about the spatial arguments, one may take the derivatives in either $x$ or $y$, so long as they are consistent in the sequel. In particular, solving for $u_0$ gives (cf. eg. \cite[p.131]{hsu2002stochastic}):
\begin{equation}\label{eq:u_0}
    u_0(x,y) = J(v)^{-1/2}.
\end{equation}
where,  with a slight abuse of notations, we let $J(v):=J(y)$ denote the volume element $\sqrt{\det \mathsf{g}}$ at $y = \exp_x(v)$. 

The next result provides an error estimate between the heat kernel $H$ and a truncation at order $N\in\N_0$ of the ansatz $\Hst$.

\begin{theorem}[Truncated ansatz error]
    \label{thm:parametrix}
    Fix $N \in \N_0$, a finite $T>0$ and $r_0 \in (0,\inj/4)$. Let $\Hst_N$ be the truncated ansatz defined, for $\tau \in (0,T)$, $x\in M$ and $y\in M$ such that $\dg(x,y)<r_0$, by
	\begin{equation*}
		\Hst_N(x,y;\tau) = \Hf\left(d_\mathsf{g}(x,y); \tau\right)\sum_{j=0}^N \tau^j u_j(x,y). 
	\end{equation*}
    Fix $x\in M$. There exists some constant $K_N > 0$ depending only on $N$, $x$, $r_0$, $T$ and the geometry of $M$, such that for any $\tau \in (0,T)$ and all $y\in M$ such that $\dg(x,y)<r_0$,
    \begin{equation}
         \label{eq:parametrix-remainder}
         \left|H(x,y;\tau)-\Hst_N(x,y;\tau)\right| \leq K_N(x,r_0,T)\tau^{N+1}
		  \Hf\left(\frac{d_\mathsf{g}(x,y)}{2}; \tau\right).
    \end{equation}
\end{theorem}

The proof is in \Cref{app:heat-proofs}. First, note that constant $K_N$ in \Cref{thm:parametrix} scales as $(1+T^{N+1})$, so \eqref{eq:ansatz} is an asymptotic expansion and in general divergent. Second, we remark that the approximation error from the truncated ansatz has been bounded using once again the  heat kernel $\Hf$ on $\R^d$, applied to the geodesic distance.

If we restrict ourselves to a truncation of order $N=1$ of the ansatz, then a second approximation of the heat kernel can be derived from $\Hst_1$ using local expansions of the coefficients $u_0$ and $u_1$.

\begin{lemma}\label{lem:err_taylor}
	Let $r_0 \in (0,\inj/4)$ and $x\in M$.
	There exists two constants $U_0(x), U_1(x) >0$ depending on the local geometry of $M$, such that, for any $y\in M$ such that $\dg(x,y)<r_0$,
	\begin{align*}
		&\left\vert u_0(x,y) -\left(1+\dfrac{1}{12}\mathrm{Ric}\left(\exp_x^{-1}(y),\exp_x^{-1}(y)\right)\right)\right\vert
		\leq  U_0(x)\dg(x,y)^3,\\ 
		&\left\vert u_1(x,y) - \dfrac{1}{6}S(x)  \right\vert
		\leq U_1(x)\dg(x,y).
	\end{align*}
\end{lemma}

\begin{proof}
	Let $v = \exp_x^{-1}(y)$, so that in particular $\vert v\vert = \dg(x,y)$. Recall that $u_0$ is given by~\eqref{eq:u_0}, where 
the normal coordinate expansion of the volume form $J$ is \cite{petersen2006riemannian}:
\begin{equation}
    J(v) = 1-\dfrac{1}{6}\mathrm{Ric}(v,v) - \dfrac{1}{12}D_v \mathrm{Ric}(v,v) + \mathcal{O}(|v|^4),
\end{equation}
the $\mathcal{O}(|v|^4)$ term contains higher derivatives of the curvature tensor.
To find a series expansion for the other coefficients, $u_0$ must be in a more amenable form. Expanding $J(v)^{-1/2}=\left(1-(1-J(v))\right)^{-1/2}$ in powers of $1-J(v)$, which is small since $|v|\leq r_0$, $u_0$ admits the expansion
\begin{equation}\label{eq:u_0 expansion}
    u_0(x,\exp_x(v)) = 1 + \dfrac{1}{12}\mathrm{Ric}(v,v)
	 + \mathcal{O}(|v|^3).
\end{equation}
For the second term in the parametrix, expanding at $x$ along $v$ it is clear that
$$ u_1(x,\exp_x(v)) = u_1(x,x) + \mathcal{O}(|v|). $$
Thus, we must expand $u_1(x,y)$ along the diagonal. By using that $\nabla_y\varsigma(x,y)|_{y=x} = 0$ together with $\Delta_y \varsigma(x,y)|_{y=x} = d$, substituting \eqref{eq:u_0 expansion} into \eqref{eq:u_i eqn} and setting $y=x$ reveals that
$$ u_1(x,x) = \Delta_yu_0(x,x).$$
Switching to normal coordinates again, the Laplacian term reduces to
\begin{align*}
    \Delta_y u_0(x,x) &= \sum_{j=1}^d \frac{\partial^2}{\partial (v^j)^2} \left(1+\dfrac{1}{12}R_{jj}v^jv^j + \mathcal{O}(|v|^3)\right)\bigg|_{v=0}\\
    &=\dfrac{1}{12}\sum_{j=1}^d 2R_{jj} =\dfrac{1}{6}S(x),
\end{align*}
where $S(x)$ is the scalar curvature of $M$ at  $x$. 
The series expansion for $u_1$ then reads
\begin{equation}\label{eq:u_1 expansion}
    u_1(x,\exp_x(v)) = \dfrac{1}{6}S(x)
	+ \mathcal{O}(|v|).
\end{equation}
As we are working in a small neighbourhood around $x$ with $|v|\leq r_0$, \eqref{eq:u_0 expansion} may be truncated via Taylor's theorem to yield
\begin{equation}
    u_0(x,\exp_x(v)) = 1+\dfrac{1}{12}\mathrm{Ric}(v,v),
	+ \rho_0(x,v)
\end{equation}
for some function $\rho_0(x,\cdot)$ bounded in the neighbourhood. Hence, $|\rho_0(x,v)| =  \vert u_0(x,y) -(1+\dfrac{1}{12}\mathrm{Ric}(v,v))\vert \leq  U_0(x) |v|^3 = U_0(x)\dg(x,y)^3$ for some constant $U_0(x)$.
 Likewise with the next coefficient \eqref{eq:u_1 expansion} in the series we have,
 \begin{equation}
     u_1(x,\exp_x(v)) = \dfrac{1}{6}S(x) 
	 + \rho_1(x,y),
 \end{equation}
 with $\vert \rho_1(x,v) \vert = \vert u_1(x,y) - \dfrac{1}{6}S(x)  \vert\leq  U_1(x)|v| =U_1(x)\dg(x,y)$ for some constant $U_1(x)$. This concludes the proof
\end{proof}

By substituting $u_0$ and $u_1$ in the truncated ansatz $\Hst_1$ by the two candidates identified above, we obtain a new approximant $\Hstt$ of the heat kernel, defined only locally around each point $x\in M$ by
\begin{equation*}
	\Hstt(x,y;\tau) = \Hf\left(d_\mathsf{g}(x,y); \tau\right)
	\left[
	1+\dfrac{1}{12}\mathrm{Ric}\left(\exp_x^{-1}(y),\exp_x^{-1}(y)\right)
	+ \dfrac{\tau}{6}S(x) 
	\right]
\end{equation*}
for any $\tau >0$ and $y\in M$ such that $\dg(x,y)<r_0 \in (0,\inj/4)$. The next corollary gives the error associated with this new approximant, and is a direct consequence of \Cref{thm:parametrix} and Lemma \ref{lem:err_taylor}.

\begin{corollary}\label{prop:err_Hloc}
	With the same notations and assumptions as \Cref{thm:parametrix} and Lemma \ref{lem:err_taylor}, we have for any $\tau \in (0,T)$ and all $x,y\in M$ such that $\dg(x,y)<r_0$,
    \begin{equation}
         \label{eq:Hloc-remainder}
		 \begin{aligned}
			         \left|H(x,y;\tau)-\Hstt(x,y;\tau)\right| \leq
		  &~\Hf\left(\frac{d_\mathsf{g}(x,y)}{2}; \tau\right)K_1(x,r_0,T)\tau^2 \\
		  &+
		  \Hf\left(d_\mathsf{g}(x,y); \tau\right)
		 \left[
			U_0(x)\dg(x,y)^3 +  U_1(x)\dg(x,y)\tau
		 \right] 
		  .
		 \end{aligned}
    \end{equation}
\end{corollary}

\subsection{Proof of the Main result}

To prove the error estimate in \Cref{prop:cov_error}, we start from the integral expression~\eqref{eq:decoupling} of the covariance function $C$ of a Whittle--Matérn GRF, and apply the results derived in the previous subsection. 

\begin{proof}

On the one hand, note that if we substitute in~\eqref{eq:decoupling}  the heat kernel $H$ for its local approximation $\Hstt$ we obtain
\begin{align*}
	\int_0^\infty \zeta_{\nu}(\tau)\Hstt(x,y;\tau)\dd\tau
	=& \int_0^\infty \zeta_{\nu}(\tau)\Hf\left(d_\mathsf{g}(x,y); \tau\right)
	\left[
	1+\dfrac{1}{12}\mathrm{Ric}\left(\exp_x^{-1}(y),\exp_x^{-1}(y)\right)
	\right]\dd\tau\\
	&+\int_0^\infty \zeta_{\nu}(\tau)\Hf\left(d_\mathsf{g}(x,y); \tau\right)
	 \dfrac{\tau}{6}S(x) 
	\dd\tau.
\end{align*} 
Using that, for $p\in\N$, 
\begin{equation*}
	\tau^p\zeta_{\nu}(\tau)=\frac{\Gamma(\nu+p)}{\Gamma(\nu)}\kappa^{-2p}\zeta_{\nu+p}(\tau)=\left(\prod_{k=1}^{p}(\nu+k-1)\right)\kappa^{-2p}\zeta_{\nu+p}(\tau),
\end{equation*}
and~\eqref{eq:mat_heat} we obtain that, by definition of $\Cloc$ in~\eqref{eq:def_cloc},
\begin{equation*}
	\int_0^\infty \zeta_{\nu}(\tau)\Hstt(x,y;\tau)\dd\tau = 
	\Cloc(\kappa\dg(x,y)\mid x,\theta_{x,y})
\end{equation*}
where $\theta_{x,y}=\exp_x^{-1}(y)/\dg(x,y)$.

Let $T>0$ and $r_0\in (0, \inj/4)$.  We write
\begin{align*}
	C(x,y)-\Cloc(\kappa\dg(x,y)\mid  x, \theta_{x,y})&=\int_0^\infty \zeta_{\nu}(\tau)(H(x,y;\tau)-\Hstt(x,y;\tau))\dd\tau \\
	=I_1+I_2+I_3
\end{align*}
where we set
\begin{align*}
	I_1 &= \int_0^T \zeta_{\nu}(\tau)\left(H(x,y;\tau)-\Hstt(x,y;\tau)\right)\dd\tau \\
	I_2 &=  \int_T^\infty \zeta_{\nu}(\tau)\left(H(x,y;\tau)-\frac{1}{\mathrm{vol}(M)}\right)\dd\tau \\
	I_3 &=  \int_T^\infty \zeta_{\nu}(\tau)\left(\frac{1}{\mathrm{vol}(M)}-\Hstt(x,y;\tau)\right)\dd\tau 
\end{align*}
Let us bound each of these integrals.

The integral $I_1$ can be bounded using the triangular inequality and \Cref{prop:err_Hloc}:
\begin{align*}
   	\vert I_1\vert 
	&\le  \int_0^T \zeta_{\nu}(\tau)\left(  \Hf\left(\frac{d_\mathsf{g}(x,y)}{2}; \tau\right)K_1(x,r_0,T)\tau^2 +
		  \Hf\left(d_\mathsf{g}(x,y); \tau\right)
		 \left[
			U_0(x)\dg(x,y)^3 +  U_1(x)\dg(x,y)\tau
		 \right]  \right)\dd\tau\\
	&\le {K_1(x,r_0,T)}\int_0^\infty \tau^{2}\zeta_{\nu}(\tau)\Hf\left(\frac{d_\mathsf{g}(x,y)}{2}; \tau\right)\dd\tau
		 +U_0(x)\dg(x,y)^3\int_0^\infty \zeta_{\nu}(\tau)
		  \Hf\left(d_\mathsf{g}(x,y); \tau\right)
			\dd\tau \\
		 &\quad + U_1(x)\dg(x,y)\int_0^\infty \tau\zeta_{\nu}(\tau)
		  \Hf\left(d_\mathsf{g}(x,y); \tau\right)
		\dd\tau,
\end{align*}
after writing $U_0(x)\dg(x,y)^3 = U_0(x)T^{3/2}(\kappa\sqrt{T})^{-3}(\kappa\dg(x,y))^3$ and $\kappa^{-2}U_1(x)\dg(x,y) = U_1(x)T^{3/2}(\kappa\sqrt{T})^{-3}(\kappa\dg(x,y))$,
\begin{align*}
	\vert I_1\vert 
	 \le~&\nu(\nu+1)K_1(x,r_0,T)T^2~(\kappa^2T)^{-2}~\Mat_{\nu+2}\left(\frac{\kappa d_\mathsf{g}(x,y)}{2}\right)\\
	&+ (\kappa\sqrt{T})^{-3}\bigg[U_0(x)T^{3/2}~(\kappa\dg(x,y))^3~\Mat_{\nu}\left(\kappa d_\mathsf{g}(x,y)\right)
	+\nu U_1(x)T^{3/2}~(\kappa\dg(x,y))~\Mat_{\nu+1}\left(\kappa d_\mathsf{g}(x,y)\right)\bigg].
\end{align*}

To bound $I_2$, we use the triangle inequality and~\eqref{eq:err_Hspect}, which gives
\begin{align*}
	\vert I_2\vert 
	&\le  K_{\mathrm{Spect}}~ T^{-d/2}\int_T^\infty \zeta_{\nu}(\tau)  e^{-\lambda_1 (\tau-T/2)}\dd\tau\\
	&\le   K_{\mathrm{Spect}}~ T^{-d/2} \int_T^\infty \zeta_{\nu}(\tau) \dd\tau
	= K_{\mathrm{Spect}}~ T^{-d/2}  \frac{(4\pi)^{d/2}\kappa^{2\nu}}{\Gamma(\nu)}\int_T^\infty \tau^{\nu+d/2-1} e^{-\kappa^2\tau}\dd\tau,
\end{align*}
thus yielding, after a change-of-variables,
\begin{equation*}
	\vert I_2\vert  \le  \frac{(4\pi)^{d/2}}{\Gamma(\nu)}  K_{\mathrm{Spect}}~ T^{-d/2}  \kappa^{-d}\,\Gamma(\nu+d/2,\kappa^2 T) =
    \frac{(4\pi)^{d/2}}{\Gamma(\nu)}  K_{\mathrm{Spect}}~~(\kappa^{2}T)^{-d/2}\,\Gamma(\nu+d/2,\kappa^2 T), 
\end{equation*}
where $\Gamma(\cdot, \cdot)$ denotes the upper incomplete Gamma function. 

Finally, to bound $I_3$, we note that for $\tau > T$, we can bound $\Hstt(x,y;\tau)$ as
\begin{align*}
	\vert \Hstt(x,y;\tau)\vert  &\le
	 \Hf\left(d_\mathsf{g}(x,y); \tau\right)
	\left[
	1+\dfrac{\dg(x,y)^2}{12}\vert\mathrm{Ric}\left(\theta_{x,y},\theta_{x,y}\right)\vert
	+ \dfrac{\tau}{6}\vert S(x) \vert
	\right]\\
		&\le
	(4\pi \tau)^{-d/2}
	\left[
	1+\dfrac{\tau}{6}\Vert\mathrm{Ric}\Vert_{\infty}
	+ \dfrac{\tau}{6}\Vert S \Vert_{\infty}
	\right]
\end{align*}
where for the second inequality we apply the inequality $xe^{-x}\le 1/2$ to $x=\dg(x,y)^2/4\tau>0$.
Using then the triangular inequality on $I_3$, and similarly to the computations for $I_2$, we obtain
\begin{align*}
	\vert I_3\vert
	&\le \int_T^\infty \zeta_{\nu}(\tau)\left(\frac{1}{\mathrm{vol}(M)}+(4\pi \tau)^{-d/2}
	\left[
	1+\dfrac{\tau}{6}\Vert\mathrm{Ric}\Vert_{\infty}
    + \dfrac{\tau}{6}\Vert S \Vert_{\infty}
	\right]\right)\dd\tau \\
	&\le 
	\frac{(4\pi)^{d/2}}{\Gamma(\nu)\,\mathrm{vol}(M)}  \kappa^{-d}\,\Gamma(\nu+d/2,\kappa^2 T)
	+ \frac{1}{\Gamma(\nu)}\Gamma(\nu,\kappa^2 T)
	+ \frac{\Vert S \Vert_{\infty}+\Vert\mathrm{Ric}\Vert_{\infty}}{6~\Gamma(\nu)} \kappa^{-2}\Gamma(\nu+1,\kappa^2 T).
\end{align*}
Using the fact that $T = 6/(\Vert S\Vert_{\infty}+\Vert\mathrm{Ric}\Vert_{\infty})$, so that $(\Vert S\Vert_{\infty}+\Vert\mathrm{Ric}\Vert_{\infty})/6=T^{-1}$, we get
\begin{align*}
	\vert I_3\vert
	&\le \frac{(4\pi)^{d/2}T^{d/2}}{\Gamma(\nu)\,\mathrm{vol}(M)}  (\kappa^{2}T)^{-d/2}\,\Gamma(\nu+d/2,\kappa^2 T)
    + \frac{1}{\Gamma(\nu)}\Gamma(\nu,\kappa^2 T)
    + \frac{1}{\Gamma(\nu)} (\kappa^{2}T)^{-1}\Gamma(\nu+1,\kappa^2 T).
\end{align*}

Finally, putting together the bounds obtained for $I_1$, $I_2$ and $I_3$, we can conclude that
\begin{align*}
\vert C(x,y)-\Cloc(\kappa\dg(x,y)\mid  x, \theta_{x,y})\vert \\
	\le K(r_0,\nu,x)\bigg[&  (\kappa^2T)^{-2}~\Mat_{\nu+2}\left(\frac{\kappa d_\mathsf{g}(x,y)}{2}\right)
	+ (\kappa\sqrt{T})^{-3}(\kappa\dg(x,y))^3~\Mat_{\nu}\left(\kappa d_\mathsf{g}(x,y)\right)\\
	&+(\kappa\sqrt{T})^{-3}(\kappa\dg(x,y))~\Mat_{\nu+1}\left(\kappa d_\mathsf{g}(x,y)\right)\\
	&+   (\kappa^{2}T)^{-d/2}\,\Gamma(\nu+d/2,\kappa^2 T)
	+  \Gamma(\nu,\kappa^2 T)
	+  (\kappa^{2}T)^{-1}\Gamma(\nu+1,\kappa^2 T) \bigg],
\end{align*}
where we take
\begin{equation*}
	K(r_0,\nu,x) =\max\left\lbrace \nu(\nu+1)K_1(x,r_0,T)T^2;\ U_0(x)T^{3/2};\ \nu U_1(x)T^{3/2} ;\ 
	 \frac{(4\pi)^{d/2}}{\Gamma(\nu)};\ \frac{(4\pi)^{d/2}T^{d/2}}{\Gamma(\nu)\mathrm{vol}(M)};\
	\frac{1}{\Gamma(\nu)}\right\rbrace
\end{equation*}
which is a constant that depends on $x$, $r_0$, $\nu$ and on the geometry of $M$.

    First, if $a>0$ and $z\ge 2\max(a-1,0)$, it holds that $\Gamma(a,z) \leq 2z^{a-1} e^{-z}$.
    Besides, for any $\alpha>0$, the map $z\mapsto z^{\alpha-1}e^{-z}$ is decreasing for $z\ge \alpha-1$. Hence, by considering  $\alpha=a+2$ and any $z_0\ge \alpha-1=a+1$, we get the bound $z^{2+a-1}e^{-z}\le z_0^{a+1}e^{-z_0}$ for any $z\ge z_0$, and therefore $\Gamma(a,z)\le 2z_0^{a+1}e^{-z_0}z^{-2}$ for any $z\ge z_0\ge \max\lbrace 2(a-1); a+1\rbrace$ and $a>0$. 
    Since $\kappa^2 T \ge \alpha_\nu:=2(\nu + (d+1)/2)$ and $d\ge 2$, we can apply this bound with $z_0=\alpha_\nu$ and $a\in\lbrace \nu+d/2; \nu;\nu +1\rbrace$ to get 
\begin{align*}
	\vert C(x,y)-\Cloc(\kappa\dg(x,y)\mid  x, \theta_{x,y})\vert
	\le K(r_0,\nu,x)\bigg[&(\kappa^2T)^{-2}~\Mat_{\nu+2}\left(\frac{\kappa d_\mathsf{g}(x,y)}{2}\right)\\
	&+ (\kappa\sqrt{T})^{-3}(\kappa\dg(x,y))^3~\Mat_{\nu}\left(\kappa d_\mathsf{g}(x,y)\right) \\
	&+(\kappa\sqrt{T})^{-3}(\kappa\dg(x,y))~\Mat_{\nu+1}\left(\kappa d_\mathsf{g}(x,y)\right)\\
	&+  2e^{-\alpha_\nu}(\kappa^2T)^{-2}(\alpha_\nu^{\nu+d/2-1}(\kappa^2T)^{-d/2}+\alpha_\nu^{\nu-1}+(\kappa^2T)^{-1}\alpha_\nu^{\nu})
	\bigg].
\end{align*}

Factorizing this expression by $(\kappa\sqrt{T})^{-3}$ and using that $\kappa\sqrt{T}\ge \sqrt{\alpha_\nu}$ then yields 
\begin{align*}
	\vert C(x,y)-\Cloc(\kappa\dg(x,y)\mid  x, \theta_{x,y})\vert \\
	\le K(r_0,\nu,x)(\kappa\sqrt{T})^{-3}\bigg[& (\kappa\dg(x,y))^3~\Mat_{\nu}\left(\kappa d_\mathsf{g}(x,y)\right) 
	+(\kappa\dg(x,y))~\Mat_{\nu+1}\left(\kappa d_\mathsf{g}(x,y)\right)\\
	&+  (\kappa\sqrt{T})^{-1}\bigg(
		\Mat_{\nu+2}\left(\frac{\kappa d_\mathsf{g}(x,y)}{2}\right) 
	+C(\nu)\bigg)
	\bigg].
\end{align*}
where we take $C(\nu)=6e^{-\alpha_\nu}\alpha_\nu^{\nu-1}$. 
\end{proof}



\subsection{Statistical consequences and local radiality}
\label{sec:local_radiality}

In this section we discuss the statistical consequences of \Cref{prop:cov_error} and define the concept of local radiality. 
We begin by studying the marginal variance by applying \Cref{prop:cov_error} to the case $x=y\in M$.

\begin{corollary}[Marginal variance]
    \label{cor:variance}
    For all $x \in M$, an approximation $\Vloc(x)$ of the variance of a Whittle--Matérn GRF is 
    \begin{align*}
         \Vloc(x) = 1+ \frac{\nu S(x)}{6\kappa^2},
    \end{align*}
    with an error behaving as 
    \begin{align*}
        \vert C(x,x)-\Vloc(x)\vert
		\le K(r_0,\nu,x)\big(1 +C(\nu)\big)~(\kappa\sqrt{T})^{-4}
     \end{align*}
\end{corollary}

\Cref{cor:variance} shows the variance of a Whittle--Matérn GRF on a closed connected Riemannian manifold
is locally affected by the (scalar) curvature of the manifold: it is amplified in areas where the scalar curvature is positive, and attenuated in areas where the scalar curvature is negative. This result explains in particular Figure \ref{fig:torus_variance} (b) where this exact behaviour was observed on the torus.  Note also that, considering the dimensionless scale $\kappa\sqrt{T}$ in \Cref{prop:cov_error} the deviation from unit-variance is  of order $(\kappa\sqrt{T})^{-2}$, and that the approximation $\Vloc$ is accurate at an order $(\kappa\sqrt{T})^{-4}$ (so an order more than when considering the covariance approximation).

The covariance expansion in \Cref{prop:cov_error} also explains \Cref{fig:allthesame}, as we can understand at which orders the geometry can induce anisotropic behaviours. 

\begin{proposition}[Isotropy to second order]
    \label{cor:anisotropy}
   Consider the case when $M$ is a two-dimensional closed connected (orientable) Riemannian manifold ($d=2$). 
   Then, the local covariance approximation $C_{\operatorname{loc}}$ in \Cref{prop:cov_error} can be simplified as
      \begin{align}
        \label{eq:split}
       \Cloc(\rho\mid x)
        =\mathrm{Mat}_\nu( \rho) 
		+ \frac{S(x)}{6\kappa^2}\bigg(
		\frac{1}{4}~\rho^2\mathrm{Mat}_\nu(\rho) 
		+ \nu~\mathrm{Mat}_{\nu+1}(\rho)
		\bigg), \quad \rho \ge 0.
    \end{align}
\end{proposition}

\begin{proof}
      Decompose the Ricci tensor into its trace and trace-free parts, 
    \begin{align*}
        \operatorname{Ric} = \frac{S(x)}{d}\,\mathsf{g} + \mathring{\operatorname{Ric}},
    \end{align*}
    where $\operatorname{tr}\mathring{\operatorname{Ric}} = 0$.
    Hence, the local covariance expansion \eqref{eq:def_cloc} splits as
   \begin{align}
        \label{eq:split_diag}
          \Cloc(\rho\mid x, \theta_{x,y})
        = \mathrm{Mat}_\nu( \rho)\left(1+\rho^2\frac{S(x)}{12d\kappa^2}\right) {+} \frac{\nu S(x)}{6\kappa^2}\,\mathrm{Mat}_{\nu+1}(\rho)\,
        {+} \frac{\rho^2}{12\kappa^2}\,\mathring{\operatorname{Ric}}(\theta,\theta)\,\mathrm{Mat}_\nu(\rho),
    \end{align}
	since $\mathsf{g}(\theta,\theta)=1$.
    The first-two terms depend on only $x$ and $r$, and all of the directional dependence enters through the final term.
    Using the fact that any two-dimensional Riemannian manifold satisfies $\mathring{\operatorname{Ric}} = \operatorname{Ric} - \frac{S(x)}{d}\,\mathsf{g}=0$ (cf. eg. \cite[Corollary 8.28]{Lee2019}), the final term vanishes thus yielding the claim.
\end{proof}

In particular, \Cref{cor:anisotropy} shows that when considering a closed connected $2$-surface, as done in \Cref{fig:allthesame} with the sphere and cow surfaces, the covariance of a Whittle--Matérn GRF behaves locally like a radial Matérn covariance with respect to the geodesic distance, with a correction term that depends on the scalar curvature but with a magnitude of order $(\kappa \sqrt{T})^{-2}$. 
Besides, directional dependence enters only for higher-order corrections (of order $(\kappa \sqrt{T})^{-3}$ and above), meaning that locally the geometry only induces negligible anisotropic effects and mainly affects the variance of the field. We thus derive our definition of local radiality from this type of behaviour.

\begin{definition}[Local radiality]
    \label{def:local-radiality}
    Let $\ell >0$ and $\delta >0$.
    A second-order random field $\cZ$ on $M$ is said to be locally radial at scale $\ell$ with accuracy $\delta$ if there are functions $g_0,g_1 \colon [0,\ell] \to \R$ and $A \colon M \to \R$ such that 
    \begin{align*}
        \big|C(x,y) - g_0(d_\mathsf{g}(x,y)) - A(x)\,g_1(d_\mathsf{g}(x,y))\big| \le \delta\,g_0(0),
    \end{align*}
    whenever $d_\mathsf{g}(x,y)\leq\ell$ .
\end{definition}

Following \Cref{def:local-radiality}, \Cref{prop:cov_error} and \Cref{cor:anisotropy}, on a closed connected Riemannian manifold of dimension $2$ with scalar curvature $S$ (for which $T=4/\Vert S\Vert_{\infty}$ since $\mathrm{Ric}=(S/2)\mathsf{g}$), every Whittle--Matérn GRF with parameters  $\nu>0$ and $\kappa > \sqrt{(\nu+3/2)\Vert S\Vert_{\infty}/2}$  is locally radial at every scale $\ell\le \inj/4$, with
\begin{align*}
     g_0(r) = \mathrm{Mat}_\nu(\kappa r),
    \qquad
    g_1(r) = \frac{1}{4}~(\kappa r)^2\mathrm{Mat}_\nu(\kappa r) 
		+ \nu~\mathrm{Mat}_{\nu+1}(\kappa r),
    \qquad
    A(x) = \frac{S(x)}{6\kappa^2},
\end{align*}
and accuracy $\delta = B(\kappa\sqrt{4/\Vert S\Vert_{\infty}})^{-3}$, for some constant $B$ depending on the geometry of $M$.

\begin{remark}
    The Whittle--Matérn fields are not the only example of locally radial fields. 
    For instance, we can consider the squared exponential fields, where $\gamma(\lambda) = \exp(-a^2 \lambda/2)$, so that the non-negative Borel measure $\mu$ of \Cref{rem:cm_Bernstein} is exactly the point mass at $\tau = a^2$.
    Here, $C(x,y) = (4\pi a^2)^{d/2}H(x,y;a^2)$ and with $\rho = \dg(x,y)/a$, we have that 
    \begin{align*}
        \Cloc(\rho \mid x, \theta_{x,y}) = e^{-\rho^2/4}\left(1+\rho^2\frac{a^2\mathrm{Ric}(\theta_{x,y},\theta_{x,y})}{12}+\frac{a^2 S(x)}{6}\right).
    \end{align*}
    In the words of \Cref{def:local-radiality} and in dimension $d = 2$,
    \begin{align*}
        A(x) = \frac{a^2S(x)}{6}, \quad g_0(r) = e^{-r^2/(4a^2)}, \quad g_1(r) = e^{-r^2/(4a^2)}\left(\frac{r^2}{4a^2}+1\right).
    \end{align*}
    The error is simpler here than in \Cref{prop:cov_error}. 
    Indeed, since $\mu$ is a point mass at $\tau=a^2$, the long-time contributions $I_2$ and $I_3$ in the proof vanish identically whenever $a^2<T$, and the accuracy is governed by the parametrix error alone.
    Likewise, the local radiality of all fields of the form $\gamma(-\Delta)W$ can be worked out, provided that $\gamma$ is completely monotone satisfying the conditions in \Cref{sec:whm}.
\end{remark}

We briefly discuss the consequences for inference. 
Firstly, as shown in \Cref{cor:anisotropy}, on two-dimensional surfaces, the fields resemble their isotropic two-point homogeneous counterparts up to order. 
Secondly, we remark that by \Cref{cor:variance}, constant-variance models are mis-specified.
A possible normalization is to consider 
\begin{align*}
    \widetilde{\cZ}(x) = \frac{\cZ(x)}{\sqrt{1+\nu S(x)/(6\kappa^2)}},
\end{align*}
 which has unit variance to the order of $(\kappa\sqrt{T})^{-4}$. 
However, mis-specification is not always a disaster.
Indeed, the departure from radiality is of size $(\kappa\sqrt{T})^{-2}$, so a large number of samples may be needed to see it.
Consider the torus of revolution with major radius $R=2$ and minor radius $r=1$.
Its scalar curvature is $S = 2\cos\phi/(r(R+r\cos \phi))$, where $\phi$ is the angle around the tube, so $S$ runs from $2/3$ on the outer equator to $-2$ on the inner one.
We take $\nu = 1$ and $\kappa = 4$.
By \Cref{cor:variance} the marginal variances at the two equators differ by the relative amount $\nu(S_{\max}-S_{\min})/(6\kappa^2) = 1/36$, slightly under three percent.
An empirical variance formed from $n$ independent realisations has relative standard deviation $\sqrt{2/n}$. 
To see a relative difference of $1/36$ at two standard deviations we therefore need $n \geq 16\cdot36^2 \approx 2\cdot10^4$ samples.

\begin{remark}\label{rem:limit_cases}
    We have thus far made no explicit mention of the case when the manifold is flat, from which we find that $\|S\|_{\infty}$ and $\| \Ric \|_{\infty}$ are both zero identically and hence $T=\infty$ in our above results.
    
    If $M$ is a simply connected, complete, non-compact Riemannian manifold, then by the Killing--Hopf theorem \cite{Lee2019} the manifold is isometric to $\R^d$. Consequently the heat kernel is simply given by the Gaussian 
    $$ H(x,y;\tau) = \dfrac{1}{(4\pi\tau)^{d/2}}\exp\left(-\dfrac{d_{\mathsf{g}}^2(x,y)}{4\tau} \right) $$
    and hence we recover the classical Euclidean Mat\'ern covariance function. Thus further implies the notion of stationarity in such a case carries over from Euclidean space. A na\"ive application of Theorem \ref{prop:cov_error} in this case implies an upper bound of infinity, despite the heat kernel having a simple closed form. The explanation for this is clear: in this situation the parametrix construction is not needed.

    If on the other hand we restrict the flat manifold $M$ to be connected and closed, it is known that $M$ is isometric to a quotient of $\R^d\setminus \Gamma$ where $\Gamma$ is a discrete group of Euclidean isometries acting freely, for example the flat torus $\mathbb{T}^d = \R^d \setminus \mathbb{Z}^d$. Then the heat kernel is given by   $$ H(x,y;\tau) = \dfrac{1}{(4\pi \tau)^{d/2}}\sum_{\gamma \in \Gamma} \exp\left(-\dfrac{\|\tilde x - \gamma \tilde y\|}{4\tau} \right) $$
    where $\tilde x,\tilde y \in \R^d$ are the lifts of $x$ and $y$ respectively \cite[Theorem 4.3]{donnelly1979asymptotic}. The parametrix ansatz still provides all coefficients $u_i = 0$ for $i\geq 1$ and $u_0=1$, however the global topology of the manifold further induces a difference from the classical Euclidean Mat\'ern covariance.
\end{remark}

\section{Numerical experiments}
\label{sec:numerics}
We now perform some numerical demonstrations by focusing on deriving the marginal variance and covariance of a Whittle--Matérn GRF with parameters $\kappa>0$ and $\beta=2$ on a two-dimensional embedded torus.

First, we compare the torus local covariance expansion with a finite element approximation of the variance, and then we verify that the error rates predicted by \Cref{cor:cov_error,cor:variance} are detectable in numerics. 
\subsection{Illustration of the toroidal local covariance expansion}\label{sec:exp_torus}
  Consider the torus with minor radius $r = 1$ and major radius $R = 2$. 
  We do not have an exact closed-form representation of the covariance function, so instead we rely on the surface FEM-based method of Jansson et al. \cite{EJ1} to approximate the covariance. 
  In essence, given a triangulation of the domain, denoted by $M_h$, and a linear finite element space on the triangulated surface with basis elements $\psi_1, \ldots \psi_{N}$, where $N$ is the number of vertices of the triangulation, we  compute the mass and stiffness matrices
  \begin{align*}
      [\mathsf M]_{ij} = ( \psi_i, \psi_j)_{L^2(M_h)}, \quad [\mathsf A]_{ij} = ( \nabla\psi_i, \nabla\psi_j)_{L^2(M_h)}, \quad 1 \leq i,j \leq N.
  \end{align*}
  Here $(\cdot,\cdot)_{L^2(M_h)}$ denotes the $L^2$ inner product on $M_h$. 
  Then, with $\mathsf M = \mathsf{C}^{\top}\mathsf{C}$ being the Cholesky decomposition of $\mathsf{M}$ the covariance of the surface FEM approximation of the field is given by 
  \begin{align}\label{eq:cov_fem}
      \mathsf{\Sigma} = \mathsf{C}^{-1}(\kappa^2\mathsf{I}+\mathsf{C}^{-\top} \mathsf A \mathsf{C}^{-1})^{-2\beta}\mathsf{C}^{-\top},
  \end{align}
  and $\mathsf{\Sigma}_{ij}$ is the covariance of the approximated field evaluated in nodal points $i$ and $j$. 

    We construct the mesh by selecting $N_\theta$ and $N_\phi$ uniformly spaced points on $[0,2\pi]$ by $0 = \theta_1 < \theta_2 < \ldots < \theta_{N_\theta} < 2\pi $ and $0 = \phi_1 < \phi_2 < \ldots < \phi_{N_\phi} < 2\pi$, so that the $i$th mesh point is given by 
    \begin{align}\label{eq:torus_param}
        &x_i= -(R + r \cos \phi_i) \sin \theta_i, ~ y_i=(R + r \cos \phi_i) \cos \theta_i,~ z_i= r \sin \phi_i.
    \end{align}
    Here, we select $N_\theta$ and $N_\phi$ by selecting a desired mesh size $h$ and setting 
    \begin{align*}
        N_\phi = \left\lceil\frac{2\pi r}{h}\right\rceil, ~N_\theta = \left\lceil\frac{N_\phi (R+r)}{r}\right\rceil.
    \end{align*}
    Note that we adapt the mesh size $h$ to the correlation scale $\rho_c=(\sqrt{8\nu}/\kappa)$ of the Whittle--Matérn GRF of interest by taking $h =\rho_c/200$. This scaling has been chosen so that the error stemming from the finite element approximation, which are of order $h^2$ at most (cf. eg. Jansson et al. \cite{EJ1}), can be ignored.

    \begin{figure}
        \centering
        \includegraphics[width=0.4\textwidth]{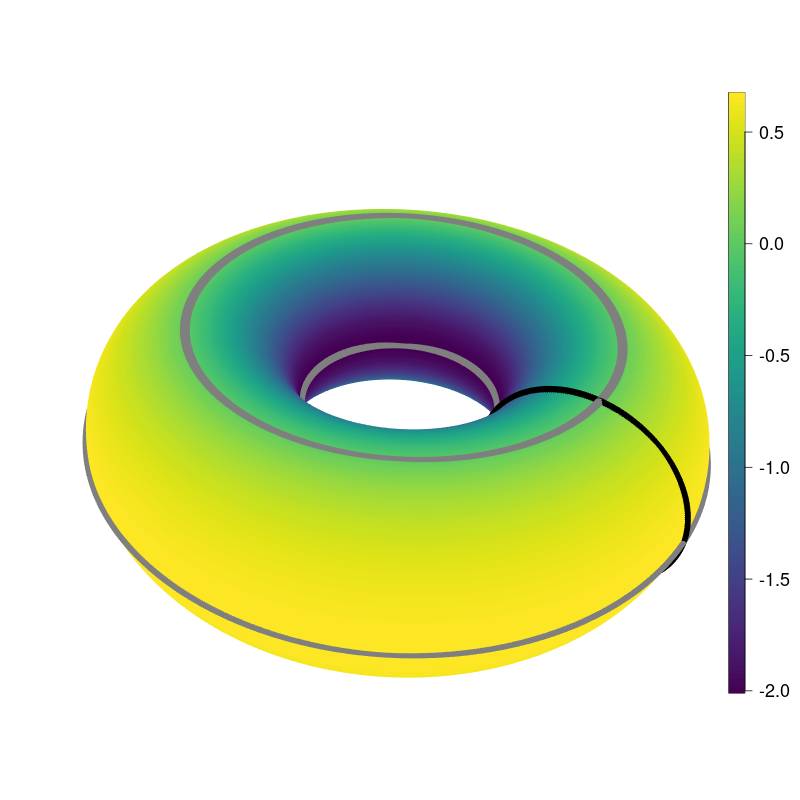}
        \caption{Representation of the meridian (in black) and great circles (in grey) used in the numerical experiment. The colours correspond to the scalar curvature field across the surface.}
        \label{fig:torus_circles}
    \end{figure}

\begin{figure}
        \centering
        \hfill
        \begin{subfigure}[c]{0.4\textwidth}
            \centering
            \includegraphics[width=\textwidth]{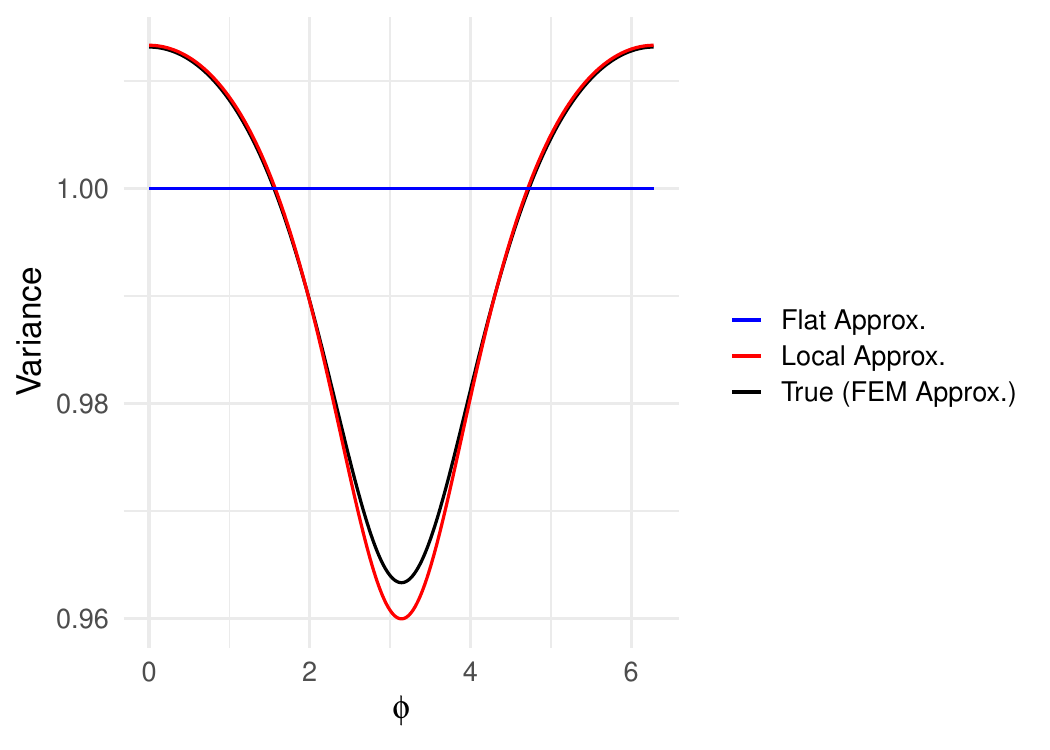}
            \caption{$\kappa=5$.}
        \end{subfigure}
        \hfill
        \begin{subfigure}[c]{0.4\textwidth}
            \centering
            \includegraphics[width=\textwidth]{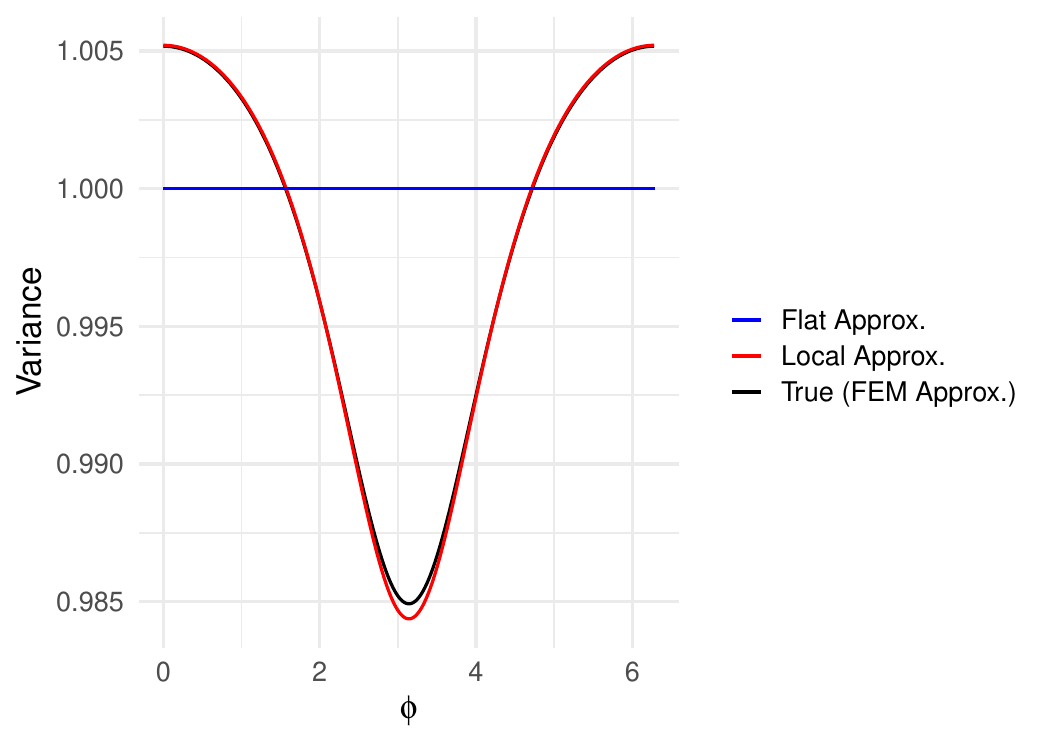}
            \caption{$\kappa=8$.}
        \end{subfigure}
        \hfill
        \caption{Comparison of the marginal variance, along a meridian, of a Whittle--Matérn GRF (True) with $\beta=2$ and two values of $\kappa$, with the local variance approximation $\Vloc$ (Local) and a unit variance (Flat).}
        \label{fig:var_exp}
    \end{figure}

    The diagonal elements of $\mathsf{\Sigma}$ in \eqref{eq:cov_fem} yield the marginal variance of the GRF across the surface, and are represented, for $\kappa=5$ and $\beta=2$, in \Cref{fig:torus_variance:b}. Then, we compute along a meridian (black circle in \Cref{fig:torus_circles}) both the marginal variance of the field and local approximation $\Vloc$ in \Cref{cor:variance}. This meridian corresponds to the point of the torus with $\theta_i=0$ in the parametrization~\eqref{eq:torus_param}. The results are displayed in \Cref{fig:var_exp}.   We do not observe a perfect agreement, and this is because the local covariance expression is only an approximation, and that it here is compared against a FEM discretization of the covariance. 
  Nevertheless, the overall behaviour is well-captured, and we observe that increasing the value of $\kappa$ reduces the misalignment between the curves, and the magnitude of the variations of the variance around 1. 

\begin{figure}
        \centering
        \hfill
        \begin{subfigure}[c]{0.4\textwidth}
            \centering
            \includegraphics[width=\textwidth]{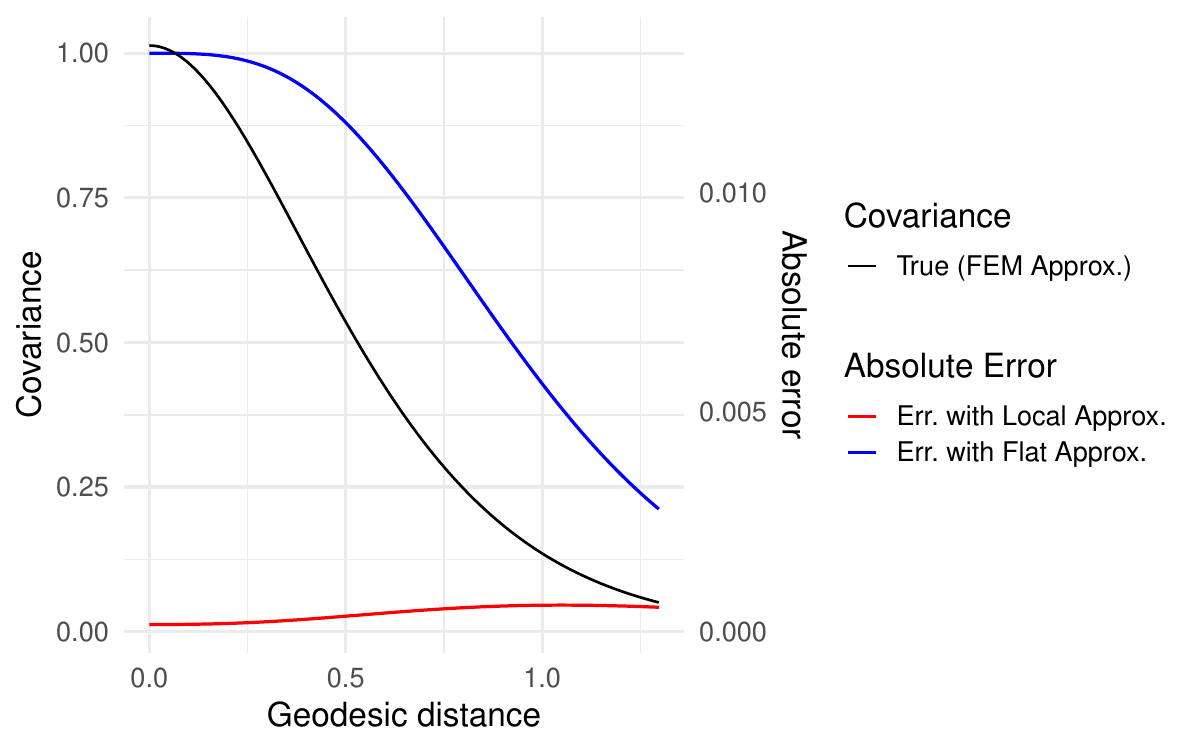}
            \caption{Along meridian, starting from outer equator.}
        \end{subfigure}
        \hfill
        \begin{subfigure}[c]{0.4\textwidth}
            \centering
            \includegraphics[width=\textwidth]{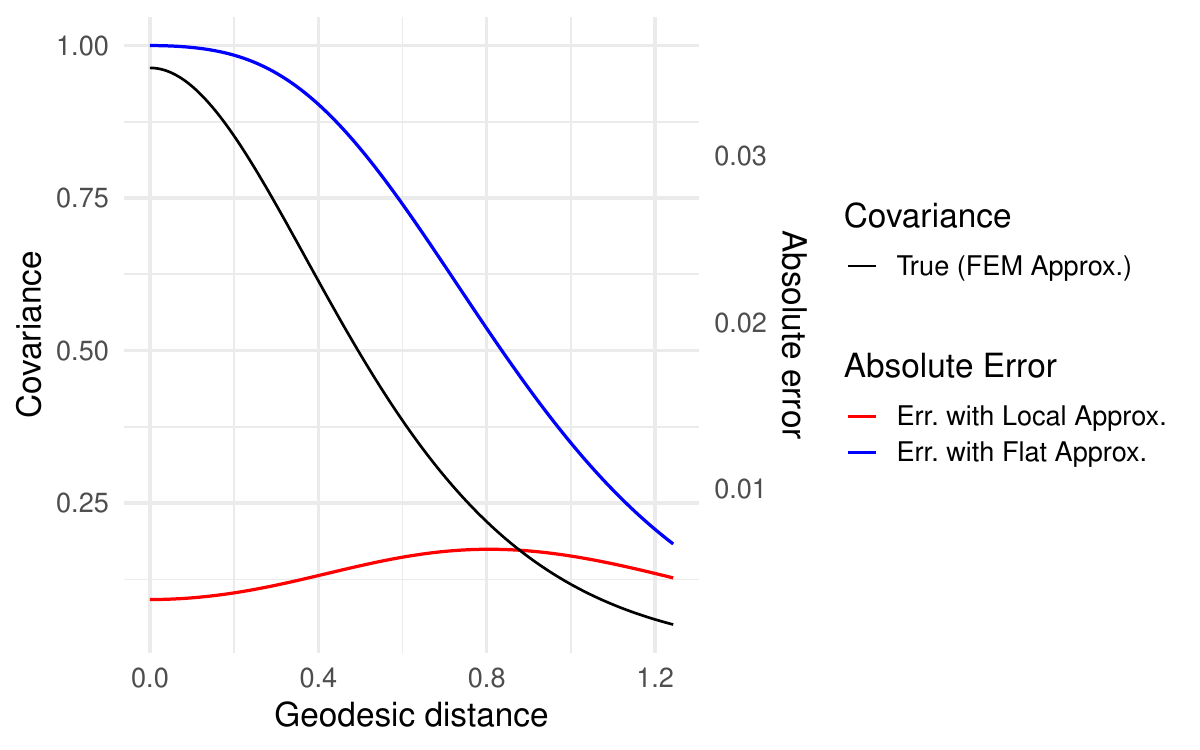}
            \caption{Along meridian, starting from inner equator.}
        \end{subfigure}
        \hfill \\
        \hfill
        \begin{subfigure}[c]{0.4\textwidth}
            \centering
            \includegraphics[width=\textwidth]{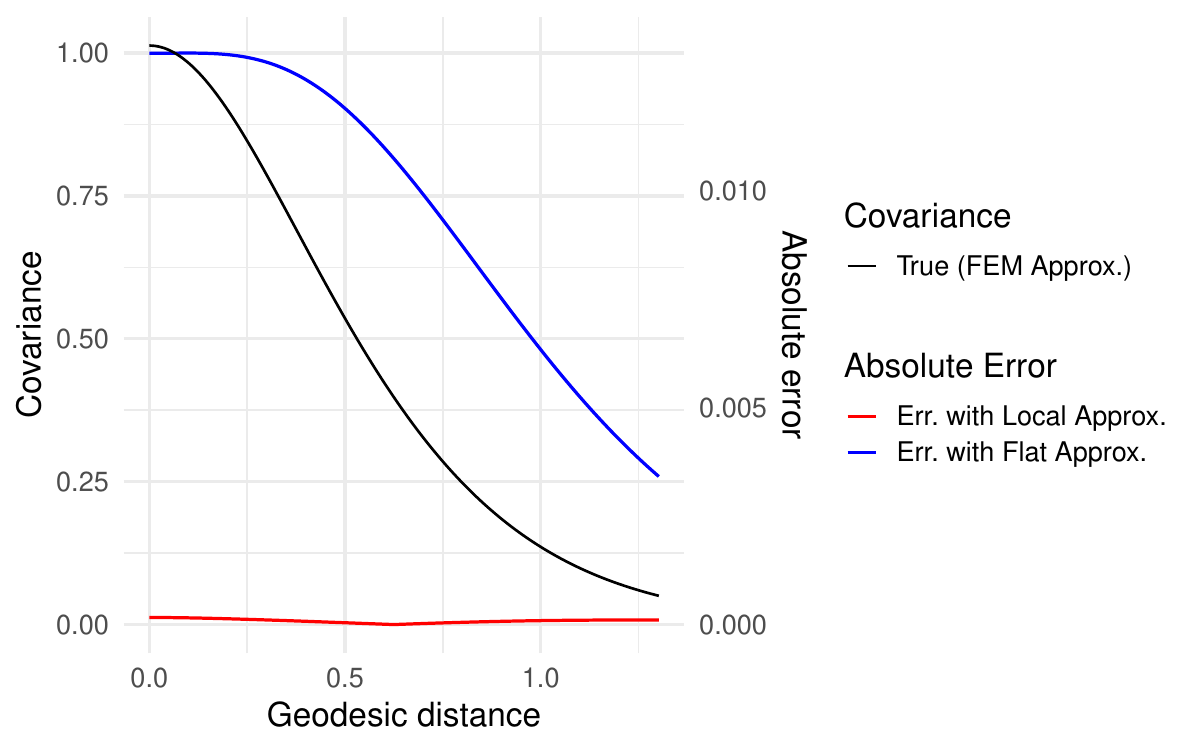}
            \caption{Along outer equator.}
        \end{subfigure}
        \hfill
        \begin{subfigure}[c]{0.4\textwidth}
            \centering
            \includegraphics[width=\textwidth]{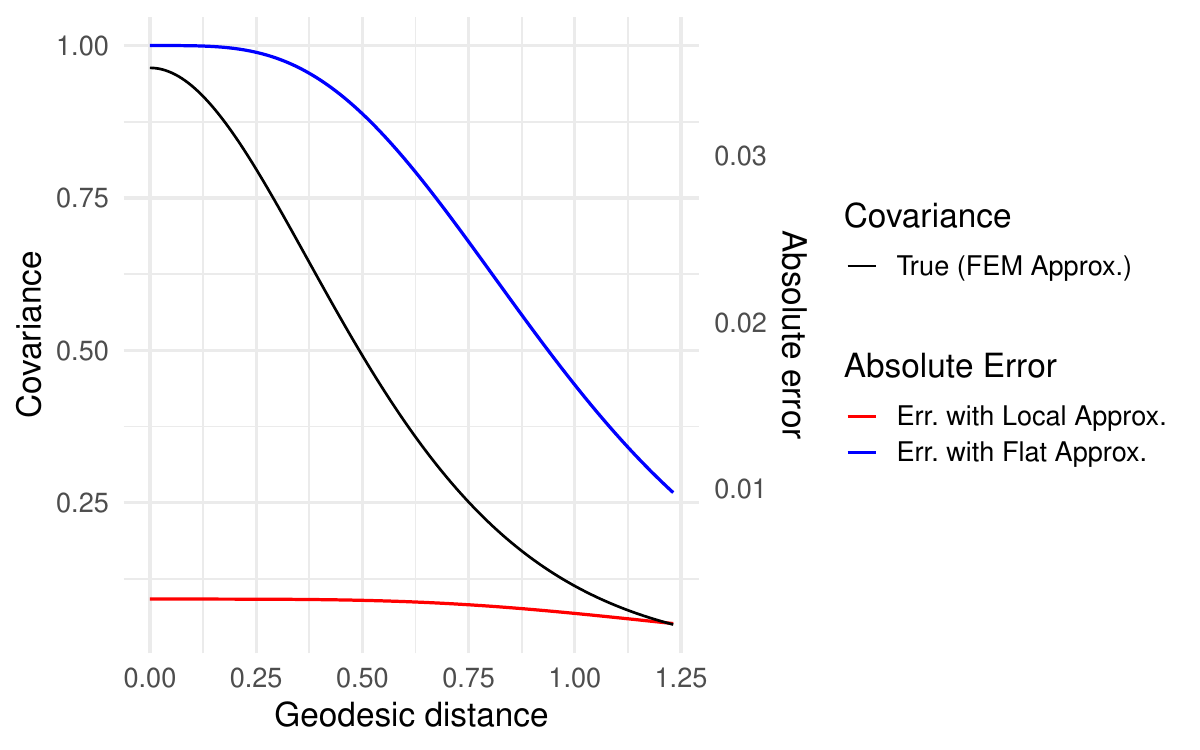}
            \caption{Along inner equator.}
        \end{subfigure}
        \hfill
        \caption{Absolute error between the covariance function (plotted in black) of a Whittle--Matérn GRF on a torus  with $\kappa=5$ and $\beta=2$ and a radial Matérn covariance (in blue) and the local covariance approximation $\Cloc$ (in red). The covariances are computed along either different part of the meridian or along the equators.}
        \label{fig:cov_exp}
    \end{figure}

    Finally, considering once again a Whittle--Matérn GRF with $\kappa=5$ and $\beta=2$, we compute the covariance of the field along the meridian, starting from three points: the outer equator ($\phi=0$), the top circle ($\phi=\pi/2$) and the inner equator ($\phi=\pi$). These covariances are compared to the local covariance approximation $\Cloc$ of \Cref{cor:cov_error}. The same experiment is done considering now points along the outer equator ($\phi=0$), the top circle ($\phi=\pi/2$) and the inner equator ($\phi=\pi$), and starting from the point $\theta=0$ (grey circles in \Cref{fig:torus_circles}). As illustrated in \Cref{fig:cov_exp}, the local approximation $\Cloc$ yields a substantial improvement in approximating the covariance over a radial Matérn model.

\subsection{Verification of error rates}\label{sec:error_rates}
  
\begin{figure}
        \centering
        \hfill
        \begin{subfigure}[c]{0.4\textwidth}
            \centering
            \includegraphics[width=\textwidth]{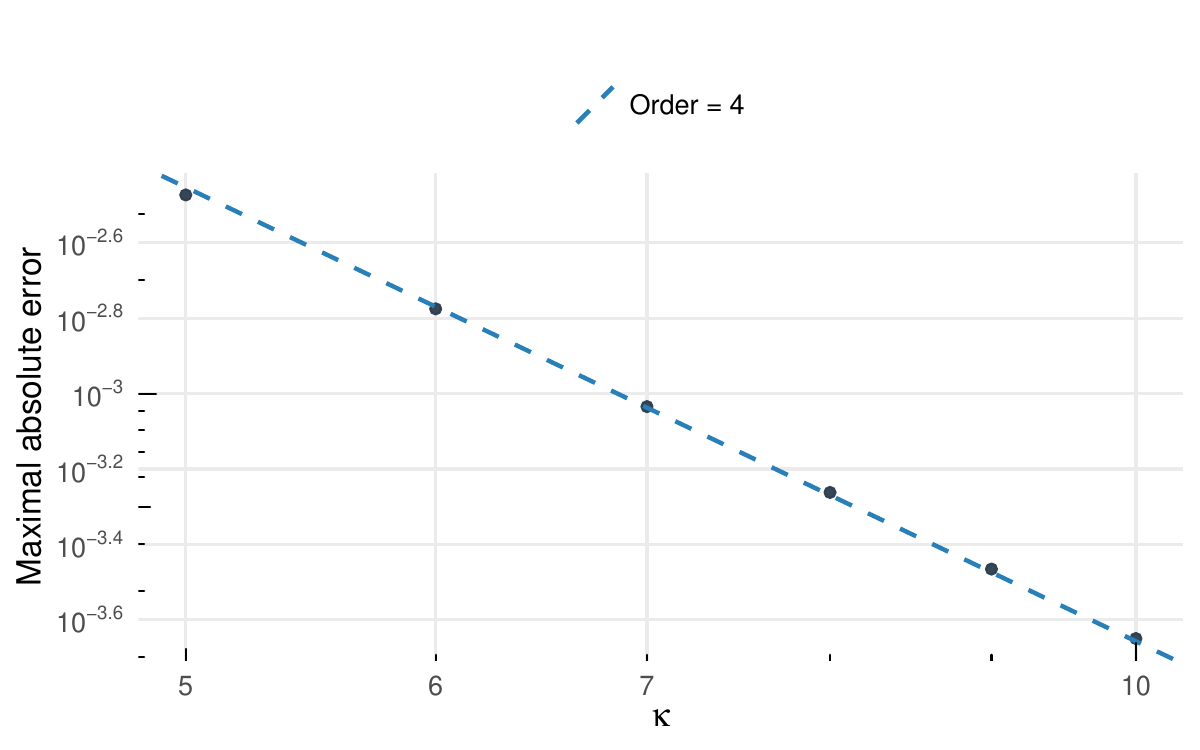}
            \caption{Absolute error on marginal variance: expected rate is $4$ (cf. \Cref{cor:variance}).}
        \end{subfigure}
        \hfill
        \begin{subfigure}[c]{0.4\textwidth}
            \centering
            \includegraphics[width=\textwidth]{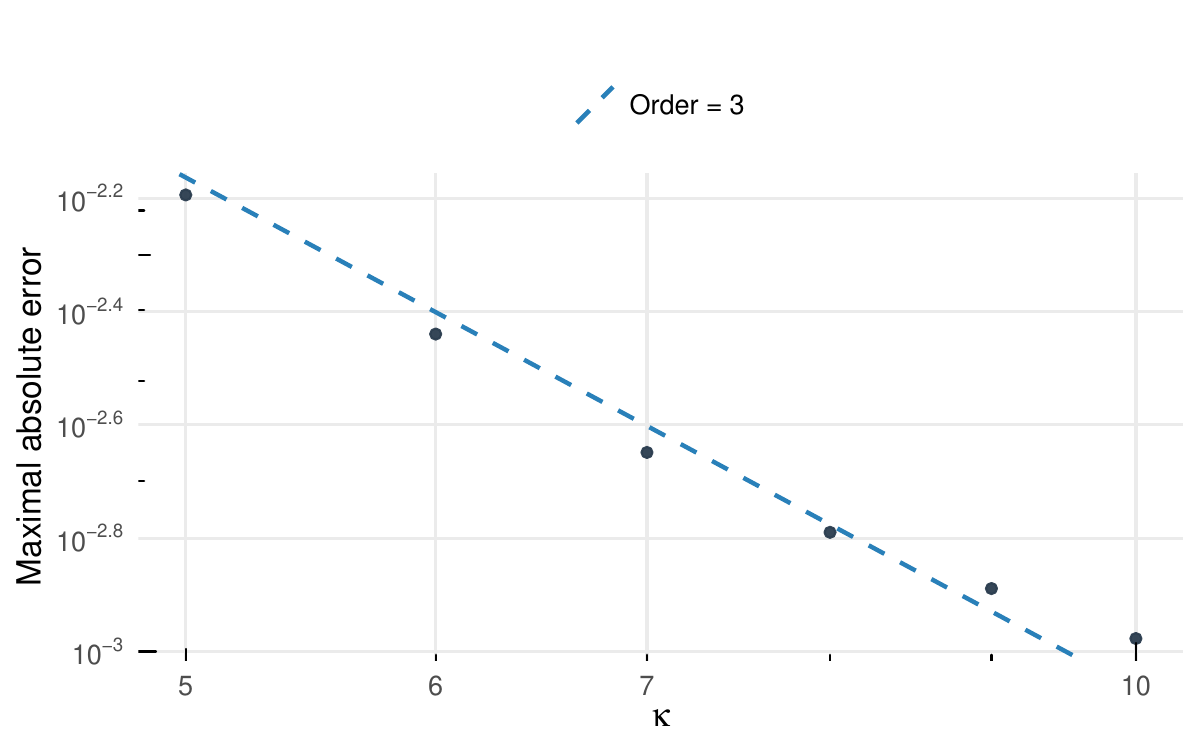}
            \caption{Absolute error on covariance: expected rate is $3$ (cf. \Cref{cor:cov_error}).}
        \end{subfigure}
        \hfill 
        \caption{Absolute error between the marginal variance or covariance function of a Whittle--Matérn GRF on a torus and the local variance $\Vloc$ or covariance approximation $\Cloc$, for $\beta=2$ and various values of $\kappa$.}
        \label{fig:err_exp}
    \end{figure}

    We now validate the rates in \Cref{cor:cov_error,cor:variance}. To do so, we repeat for various values of $\kappa$ the computations of marginal variance and covariance function of Whittle--Matérn GRF on a torus made in the previous subsection. We consider $\kappa \in\lbrace 4,5,\dots,10\rbrace$ and for each case, we compute the maximal observed absolute error between the marginal variance or covariance of the field, and its local approximation, along a meridian or great circle. The results are displayed in \Cref{fig:err_exp}, and confirm the rates of decrease of the approximation error with $\kappa$ that were predicted by \Cref{cor:cov_error,cor:variance}.

\section{Discussion}
In this work, we have studied the local behaviour of Whittle--Matérn fields on Riemannian manifolds. 
We have recapitulated the connection between geometry of the domain and the properties of the field, and in particular, that if the covariance of all fields on a closed Riemannian manifold statistically invariant under the action of a compact Lie group depends only on the geodesic distance, then the manifold is necessarily two-point homogeneous, that is, the geometric setting is restrictive. 
We have demonstrated that the covariance of Whittle--Matérn fields on surfaces does not automatically depend on the geodesic distance only, so radiality is not a satisfactory substitute for stationarity. 
As a remedy, we offer a definition of local radiality via a covariance function expansion, and show that Whittle--Matérn fields on closed manifolds behave locally as their Euclidean counterpart up to a curvature-dependent correction built from the Ricci and scalar curvatures. 

\section{Acknowledgements}
 The work of EJ was funded by Knut and Alice
Wallenberg Foundation grant no. 2024.0440.
The work of AL was supported
by the European Union (ERC, StochMan, 101088589, PI A. Lang). Views and opinions
expressed are however those of the author(s) only and do not necessarily reflect those of the
European Union or the European Research Council. Neither the European Union nor the
granting authority can be held responsible for them. MP acknowledges the support of the Chaire Geolearning funded by Andra, BNP-Paribas, CCR and SCOR Foundation.

\bibliographystyle{plain}
\bibliography{refs}

\appendix

\section{Curvatures}\label{appen:curvature}
In this appendix, we briefly explain the two curvatures appearing in the heat kernel expansion of \Cref{lem:err_taylor}.
The \emph{scalar curvature} $S(x)$ is a single number at each point, with units of inverse square length. 

Let $D$ be the Levi--Civita connection on $M$. For $X,Y,Z \in T_xM$, the Riemannian curvature tensor is defined as
$$ R(X,Y)Z = D_XD_Y Z - D_Y D_X Z + D_{[X,Y]}Z $$
which measures the discrepancy of transporting a tangent vector $Z$ in parallel along two sides of a parallelopiped with sides generated by the tangent vectors $X$ and $Y$. 

\begin{figure}[h]
    \centering
    \includegraphics[width=1\linewidth]{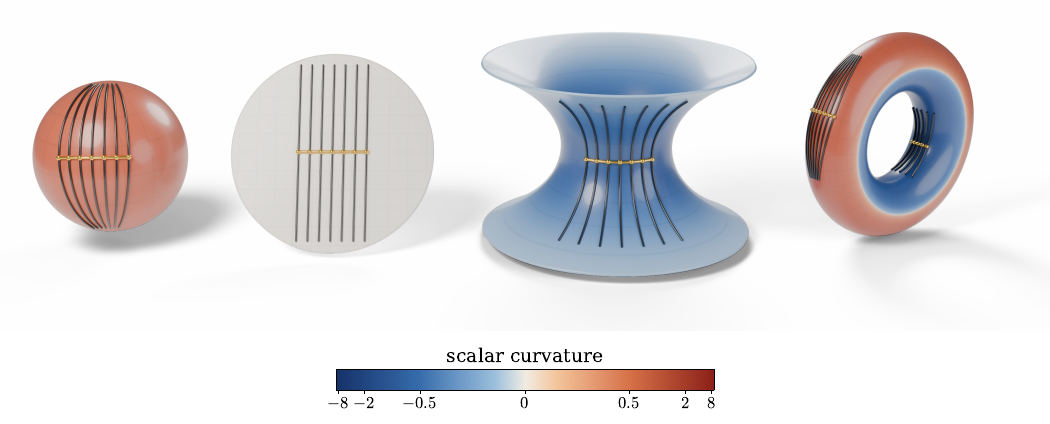}
        \caption{Illustration of the two curvatures used in the expansion.}
    \label{fig:curvature}
\end{figure}

The \emph{Ricci curvature} is defined as the trace of the Riemannian curvature tensor with respect to the metric $\mathsf{g}$,
$$ \Ric(X,Y) = \sum_{i=1}^d \mathsf{g}(R(X,X_i)X_i,Y) $$
where $\{X_i\}_{i=1}^d$ is an orthonormal basis on $T_xM$.
The Ricci curvature carries also directional information. 
It takes a tangent vector $X$ at a point $x$, and measures the volume deficit along the geodesic leaving $x$ in the direction $X$. 
In other words, it measures how nearby geodesics fan out in case of negative curvature, stay parallel in the flat case and collapse towards each other for positive curvature. 
The scalar curvature is obtained by taking the trace of the Ricci curvature. 
We illustrate the curvature concepts in \Cref{fig:curvature}.

The \emph{Scalar curvature} is the contraction of the Ricci curvature with respect to the metric;
$$ S(x) = \sum_{i=1}^d \Ric(X_i,X_i)/ $$
In essence, the scalar curvature measures how much room there is near $x$ compared to flat space. Positive scalar curvature means less room, and negative means more. 

\section{Invariance proofs} \label{app:inv_proofs}

\begin{proof}[Proof of \Cref{prop:two-point}]
         That transitivity on the level sets implies radiality is the second part of \Cref{lem:rad_invar}.
         For the reverse statement, we suppose that $\widetilde G$ does not act transitively on $\Sigma_r$ for some $r \in [0,\operatorname{diam}(M)]$. Then, there is pairs $(p,q),(p',q') \in \Sigma_r$ in different $\widetilde{G}$-orbits.  
         As the action is continuous, both orbits are compact and hence closed.
         By Urysohn's lemma there is a $\varphi\in C(M\times M)$ with $0\le\varphi\le 1$, $\varphi = 1$ on $\widetilde G\cdot(p,q)$ and $\varphi=  0$ on $\widetilde G\cdot(p',q')$.

         We average the Urysohn function over $\widetilde{G}$, 
        \begin{align*}
            \psi(x,y) = \int_{\widetilde G} \varphi(h\cdot(x,y))\,\dd\mu_{\widetilde G}(h),
        \end{align*}
        with $\mu_{\widetilde G}$ the normalised Haar measure, existing due to the compactness of the group. 
        Note that $\psi$ is continuous. 
        Indeed, the map $\widetilde G\times (M\times M)\to\R$, $(h,(x,y))\mapsto\varphi(h\cdot(x,y))$, is continuous on a compact space, so it is therefore uniformly continuous. 
        Thus, given an $\eta >0$, there is a neighbourhood $U$ of $(x,y)$ with $|\varphi(h\cdot(x,y))-\varphi(h\cdot(x',y'))|<\eta$ for all $(x',y')\in U$ and all $h$.
    Since $\mu_{\widetilde G}$ is a probability measure, $|\psi(x,y)-\psi(x',y')|\le\eta$ on $U$.
        By virtue of the averaging, the function is also $G$-invariant and symmetric. 
        Further, $\psi(p,q) = 1$ and $\psi(p',q') = 0$.
        
        If $\psi$ was positive-definite, it would be a covariance function of a field that is by assumption $G$-invariant but which has a covariance function that does not depend on only the distance, as $d_{\mathsf g}(p,q) = d_{\mathsf g}(p',q')$ and so should by assumption, have the same covariance. In other words, the conclusion would have followed at once.  
        However, $\psi$ is not necessarily positive-definite. 
        The idea is instead to use it to perturb a genuine covariance function $C(x,y)$, which for a small enough perturbation in the direction of $\psi$ should remain a covariance function, but one which also validates the assumption. 

        As we require control on the decay of the Fourier coefficients of $\psi$, we first smooth it.
        To this end, let $s>0$ and let 
    \begin{align*}
        \psi_s(x,y) \coloneqq \int_M\!\!\int_M H(x,x';s)\,H(y,y';s)\,\psi(x',y')\,\dd\mathrm{vol}(x')\dd\mathrm{vol}(y') .
    \end{align*}
    This function is continuous since $H(\cdot,\cdot;s)$ is continuous on the compact space $M\times M$ for fixed $s>0$, hence bounded and uniformly continuous, and $\psi$ is integrable.
    Further $\psi_s$ is symmetric  as the same kernel is used in both arguments and $\psi$ is symmetric.
    Moreover, it is $G$-invariant, as substituting $x'=g\cdot u$ and $y'=g\cdot v$ and using that $g$ preserves $\dd\mathrm{vol}$, that $H(g\cdot x,g\cdot u;s)=H(x,u;s)$, and that $\psi$ is invariant, turns the integral defining $\psi_s(g\cdot a,g\cdot b)$ into the one defining $\psi_s(a,b)$.

    The unsmoothed function $\psi$ separated the orbits due to being the averaging of the Urysohn function. 
    The smoothed version does this as well, provided that $s$ is small enough. 
    Indeed, the heat semigroup satisfies  for all $f\in C(M)$ that  
    \begin{align*}
        \sup_{x\in M}\left|\int_M H(x,x';s)f(x')\dd\mathrm{vol}(x') - f(x)\right| \longrightarrow 0,
    \end{align*}
    as $s\downarrow 0$.
    Applying this in each argument gives $\psi_s\to\psi$ uniformly on $M\times M$.
     Since $\psi(p,q)=1$ and $\psi(p',q')=0$, we can choose $s>0$ small enough that $\psi_s$ differs from $\psi$ by less than $\tfrac14$ everywhere, meaning that
    \begin{align*}
        \psi_s(p,q)-\psi_s(p',q') \ge 1 - \tfrac12 = \tfrac12 .
    \end{align*}
    We fix a small enough $s$ for the remainder of the proof. 
    
    Then, the functions $(x,y) \mapsto e_i(x)e_j(y)$ are an orthonormal basis of $L^2(M\times M)$. 
     Write
    \begin{align*}
      &  \Psi_{ij} = \int_M\!\!\int_M \psi(x,y)\,e_i(x)e_j(y)\dd\mathrm{vol}(x)\dd\mathrm{vol}(y),\\
       & \Psi^s_{ij} = \int_M\!\!\int_M \psi_s(x,y)\,e_i(x)e_j(y)\dd\mathrm{vol}(x)\dd\mathrm{vol}(y).
    \end{align*}
    We now insert $H(x,x';s) = \sum_i e^{-s\lambda_i}e_i(x)e_i(x')$ into the definition of $\psi_s$. 
    Orthonormality yields that 
    \begin{align*}
        \Psi^s_{ij} = e^{-s(\lambda_i+\lambda_j)} \Psi_{ij}  
    \end{align*}
    and that 
    \begin{align*}
        |\Psi_{ij}| \le  \norm{\psi}{L^2(M\times M)}.
    \end{align*}

    Fix any $\gamma$ for which $\sum_i \gamma^2(\lambda_i)<\infty$ and $\gamma^2(\lambda)\ge c\,(1+\lambda)^{-m}$ for some $c,m>0$.
    The Whittle--Mat\'ern choice $\gamma(\lambda)=(\kappa^2+\lambda)^{-\beta}$ with $2\beta>d/2$ is one such function.
    Let $C_\gamma(x,y) = \sum_i \gamma^2(\lambda_i)e_i(x)e_i(y)$, and set $C_\vartheta = C_\gamma + \vartheta\psi_s$.
    We check that $C_\vartheta$ is a valid covariance function.
    
    We first check that the function is positive definite. 
    To this end, let $x_1, \ldots x_n \in M$ and $c_1, \ldots, c_n$ be an arbitrary set of points and coefficients. 
    It holds that 
    \begin{align*}
        \sum_{k,l} c_{k}c_l C_\gamma(x_k,x_l) = \sum_{k,l,i}  c_{k}c_l \gamma^{2}(\lambda_i) e_i(x_k)e_i(x_l)  = \sum_{i} \gamma^2(\lambda_i) v_i^2,  
    \end{align*}
    where $v_i = \sum_k c_k e_i(x_k)$. Likewise, 
    \begin{align*}
        \sum_{k,l} c_k c_l \psi_s(x_k,x_l) = \sum_{k,l,i,j}  c_{k}c_l \Psi^s_{i,j} e_i(x_k)e_j(x_l) = \sum_{i,j} e^{-s(\lambda_i+\lambda_j)}\Psi_{i,j} v_iv_j.
    \end{align*}
    Note that by Cauchy--Schwarz, 
    \begin{align*}
        \left|\sum_{i,j} e^{-s(\lambda_i+\lambda_j)} \Psi_{i,j} v_iv_j\right| &\leq \norm{\psi}{L^2(M\times M)} \left(\sum_{i} |v_i| e^{-s\lambda_i}\right)^2\\
        &\leq \norm{\psi}{L^2(M\times M)} \left(\sum_i \frac{e^{-2s\lambda_i}}{\gamma^2(\lambda_i)}\right)\sum_i \gamma^2(\lambda_i)v_i^2,
    \end{align*}
    where $\sum_i \frac{e^{-2s\lambda_i}}{\gamma^2(\lambda_i)} < \infty$ since $1/\gamma^2$ grows at most polynomially. 
    
    Therefore, we have that 
    \begin{align*}
        \sum_{k,l} c_{k}c_l C_\vartheta(x_k,x_l) =  \sum_{i} \gamma^2(\lambda_i) v_i^2+ \vartheta\sum_{i,j} e^{-s(\lambda_i+\lambda_j)}\Psi_{i,j} v_iv_j,
    \end{align*}
    so for $0 < \vartheta< \frac{1}{\norm{\psi}{L^2(M\times M)} \left(\sum_i \frac{e^{-2s\lambda_i}}{\gamma^2(\lambda_i)}\right)} \coloneqq K_{\gamma, s}$,
    \begin{align*}
        \sum_{k,l} c_{k}c_l C_\vartheta(x_k,x_l) &=  \sum_{i} \gamma^2(\lambda_i) v_i^2+ \vartheta\sum_{i,j} e^{-s(\lambda_i+\lambda_j)}\Psi_{i,j} v_iv_j \\
        & \geq (1 - \vartheta/K_{\gamma,s}) \sum_i \gamma^2(\lambda_i)v_i^2 \geq 0.
    \end{align*}
    Thus, we have a continuous, symmetric and $G$-invariant covariance function. 
    Finally, recall that the distance between $p$ and $q$ is the same as that between $p'$ and $q'$. 
    However, 
    \begin{align*}
        C_\vartheta(p,q)-C_\vartheta(p',q') = \left(C_\gamma(p,q)-C_\gamma(p',q')\right) + \vartheta\left(\psi_s(p,q)-\psi_s(p',q')\right).
    \end{align*}
    This is a linear function of $\vartheta$, and it attains $0$ at the point
    \[\vartheta = -\left(C_\gamma(p,q)-C_\gamma(p',q')\right)/\left(\psi_s(p,q)-\psi_s(p',q')\right).\]
    Thus, picking any other $\vartheta$ in the interval $(0,K_{\gamma, s})$ yields a random field where the covariance takes different values at $(p,q)$ and $(p',q')$, meaning that the assumption fails. 
    Thus, radiality of every $G$-invariant field forces $\widetilde G$ to act transitively on $\Sigma_r$ for every $r$.

    The final step is to connect $\widetilde{G}$ to $G$. 
    Orbits of compact groups acting continuously on a closed Riemannian manifold are closed, and two orbits are either disjoint or equal. 
    A connected space is not a union of two disjoint non-empty closed sets. 

    Now, fix a pair $(x,y) \in \Sigma_r$ with $0 < r < \inj$.
   Consider the transposition $(x,y) \mapsto (y,x)$. 
   It commutes with the diagonal action, so $\widetilde G\cdot(x,y) = G\cdot(x,y)\cup G\cdot(y,x)$, and both of these are compact, hence closed, since $G$ is compact and acts continuously.
   These two orbits are distinct, so they are disjoint. 

   Now, we project onto the first coordinate. 
   This gives, by the fact that $r < \inj$, that $M = G\cdot x\cup G\cdot y$.
   Both $G \cdot x$ and $G \cdot y$ are orbits. 
   As $M$ is connected, the orbits are equal. Thus, $G$ acts transitively on $M$. 

  Now intersect $\Sigma_r$ with $\lbrace x\rbrace\times M$, the set of pairs whose first entry is $x$.
        Since intersection distributes over union,
        \begin{equation*}
            \Sigma_r\cap(\lbrace x\rbrace\times M) = \big[G\cdot(x,y)\cap(\lbrace x\rbrace\times M)\big]\cup\big[G\cdot(y,x)\cap(\lbrace x\rbrace\times M)\big],
        \end{equation*}
        where the two sets on the right are disjoint, the two orbits being disjoint, and closed, each being an intersection of closed sets.
        The set on the left is $\lbrace x\rbrace\times\lbrace b\in M : \dg(x,b)=r\rbrace$, which since $r<\mathrm{Inj}(M)$ is the image under $\exp_x$ of the sphere of radius $r$ in $T_xM$, and hence connected because $d\ge 2$.
        So one of the two sets on the right is empty, and it is not $G\cdot(x,y)\cap(\lbrace x\rbrace\times M)$, which contains $(x,y)$.
        Hence $\Sigma_r\cap(\lbrace x\rbrace\times M)\subseteq G\cdot(x,y)$.

    Finally take a pair $(a,b)\in\Sigma_r$ and pick $g\in G$ with $ga=x$. 
    Then $\dg(x,gb)=\dg(a,b)=r$, 
    so $g\cdot(a,b)$ lies in the intersection and therefore in $G\cdot(x,y)$, giving $(a,b)\in G\cdot(x,y)$.
    Hence $\Sigma_r=G\cdot(x,y)$, which contains $G\cdot(y,x)$ and contradicts disjointness.
    Therefore, the two orbits coincide and $G$ acts transitively on $\Sigma_r$ for every $r<\inj$.

    Transitivity on the level sets says exactly that the isotropy group of a point acts transitively on the unit sphere of the tangent space at that point, and a complete connected Riemannian manifold with that property is two-point homogeneous.
    The classification of the compact connected two-point homogeneous spaces \cite{Wang1952} then gives the list in the statement.
     \end{proof}
 
\section{Heat kernel proofs}
\label{app:heat-proofs}
\begin{proof}[Proof of \Cref{thm:parametrix}] 

	We start by extending the definition of the ansatz~\eqref{eq:ansatz}.
	To do so, choose a radial smoothing function on $TM$ $\chi \in C_c^\infty(TM)$ such that $0\leq \chi \leq 1$ with $\chi(x,v)=1$ for $|v|\leq r_0$ and $\chi(x,v)=0$ for $|v|\geq 2r_0$. 
By introducing this cut-off device, derivatives of $\chi$ only appear in the annulus $r_0\leq d_\mathsf{g}(x,y)\leq 2r_0$ where the Gaussian $e^{-d_\mathsf{g}^2(x,y)/(4\tau)}$ is exponentially small as $\tau \rightarrow 0$. 
We then consider the truncated series $H_N$ given for every integer $N\geq 0$ by
\begin{equation}\label{eq:H_N}
    H_N(x,y;\tau) = (4\pi\tau)^{-d/2}e^{-d_\mathsf{g}^2(x,y)/(4\tau)}\chi(x,\exp_x^{-1}(y))\sum_{j=0}^N \tau^j u_j(x,y), \quad x,y \in M, \tau < T.
\end{equation}
In particular note that if $\dg(x,y)<r_0$, this expansion coincides with our previous definition of $\Hst_N$. 

        Set $v=\exp^{-1}_x(y)$. We consider two cases: $|v|\leq r_0$ and $r_0<|v|\leq 2r_0$. Outside of this disk, $\chi(x,v)=0$ hence $H_N(x,y;\tau)=0$ implying that the error is governed completely by uniform bounds on the heat kernel.

    Moving forward, first consider $|v|\leq r_0$. In this case, $\chi(x,v)=1$ and so we write with ease
    \begin{align*}
        H_N(x,y;\tau) &= (4\pi\tau)^{-d/2}e^{-d_\mathsf{g}^2(x,y)/(4\tau)}\sum_{j=0}^{N}\tau^j u_j(x,y)\\
        &=q_\tau(x,y)U_N(x,y;\tau)
    \end{align*}
    where $q_\tau(x,y) = (4\pi\tau)^{-d/2}e^{-d_\mathsf{g}^2(x,y)/(4\tau)}$ and 
    $U_N(x,y;\tau) = \sum_{j=0}^N\tau^ju_j(x,y)$.
    Now $\varsigma$ and $q_\tau$ satisfies the following relations
    \begin{equation}\label{eq:q_tau identites}
       \nabla_y\varsigma = -\exp_y^{-1}(x), \quad |\nabla_y\varsigma|^2 = 2\varsigma,\quad \nabla_yq_\tau = -\dfrac{q_\tau}{2 \tau}\nabla_y\varsigma,\quad \dfrac{\Delta_yq_\tau}{q_\tau} = -\dfrac{\Delta_y \varsigma}{2\tau} + \dfrac{\varsigma}{2\tau^2},
    \end{equation}
    which can be verified by direct computations. Thus, for each power of $\tau^j$ in $H_N(x,y;\tau)$,
    \begin{align*}
        (\partial_\tau - \Delta_y)(q_\tau \tau^j u_j)&=\dfrac{1}{2}q_\tau \tau^{j-1}(2\mathsf{g}(\nabla_y\varsigma,\nabla_yu_j) + (\Delta_y\varsigma - d+2j)u_j) - q_\tau\tau^j\Delta_yu_j\\
        &=q_\tau\tau^{j-1}\Delta_y u_{j-1} - q_\tau \tau^j\Delta_y u_j
    \end{align*}
    for $j\geq 1$ and 
    $$ (\partial_\tau - \Delta_y)q_\tau\tau^0u_0 = -q_\tau\tau^0\Delta_yu_0 $$
    for $j=0$. 
    Summing up each of these terms, we find that the defect
    \begin{align*}\label{eq:K_N identity}
        \mathcal{K}_N &:=  (\partial_\tau - \Delta_y)H_N
		=(\partial_\tau - \Delta_y)(q_\tau U_N)\\
        &=\sum_{j=1}^N(\partial_\tau - \Delta_y)(q_\tau\tau^ju_j) - q_\tau\Delta_yu_0\\
        &=q_\tau\sum_{j=1}^N\left(\tau^{j-1}\Delta_yu_{j-1} - \tau^{j}\Delta_yu_j\right) - q_\tau \Delta_yu_0\\
        &=q_\tau\left( \Delta_yu_0 - \tau^N \Delta_yu_N  \right) - q_\tau\Delta_yu_0\\
        &=-q_\tau \tau^N \Delta_yu_N ,\numberthis
    \end{align*}
    the sum telescoping.
    Hence, as $H$ is $C^{\infty}_b$ on the disk $B_{r_0}(x)$ centered at $x$ and of radius $r_0$, thus giving $\vert \Delta_y u_N \vert\leq C_1(x,N,r_0)=\sup\limits_{B_{r_0}(x)} \vert \Delta_y u_N \vert$. So, we may bound $\mathcal{K}_N$ in the region $|v|\leq r_0$ by
    \begin{equation}\label{eq:defect bound interior}
        |\mathcal{K}_N(x,y;\tau)| \leq C_1(x,N,r_0) (4\pi)^{-d/2} \tau^{N-d/2}e^{-\varsigma/(2\tau)}.
    \end{equation}

    Let us now bound the same quantity in the annulus $r_0<|v|\leq 2r_0$, the presence of the derivatives of the cut-off function $\chi$ is apparent. Thus, we concentrate on first simplifying the expression 
     $(\partial_\tau - \Delta_y)(q_\tau \tau^ju_j\chi)$, $j\in \mathbb{N}_0$. With $\chi$ only depending on position, using the product rule for Laplacian applied to two functions $f_1,f_2 \in C^2(M)$, $\Delta (f_1 f_2) = f_2\Delta f_1 + 2\mathsf{g}(\nabla f_1,\nabla f_2) + f_1 \Delta f_2$, with $f_1 = q_\tau \tau^j u_j$ and $f_2 = \chi$, we arrive at
     \begin{align*}
          \cK_N &=  (\partial_\tau - \Delta_y)(H_N\chi)= (\partial_\tau - \Delta_y)(q_\tau U_N\chi) \\
          &= \chi (\partial_\tau-\Delta_y)(q_\tau U_N) - 2\mathsf{g}(\nabla_y\chi,\nabla_y (q_\tau U_N)) - q_\tau U_N\Delta_y\chi.
     \end{align*}
     Then applying the identities \eqref{eq:q_tau identites} and \eqref{eq:K_N identity}, this amounts to bounding
     \begin{align*}
        \cK_N &= -q_\tau \tau^N\chi\Delta_y u_N - 2 \mathsf{g}(\nabla_y\chi,q_\tau \nabla_y U_N + \nabla q_\tau U_N) - q_\tau U_N\Delta_y\chi\\
		&= -q_\tau \tau^N\chi\Delta_y u_N - 2 \mathsf{g}(\nabla_y\chi,q_\tau \nabla_y U_N + \dfrac{q_\tau}{2 \tau}\exp_y^{-1}(x) U_N) - q_\tau U_N\Delta_y\chi\\
        &=-q_\tau\tau^N\chi\Delta_yu_N - \dfrac{U_Nq_\tau}{\tau} \mathsf{g}(\nabla_y\chi,\exp_y^{-1}(x))
        - 2q_\tau\sum_{j=0}^N\tau^j\mathsf{g}(\nabla_y\chi,\nabla_yu_j) - q_\tau U_N\Delta_y\chi.
     \end{align*}
	 Since $0<\tau \le T$ and using the Cauchy--Schartz inequality, we have
	      \begin{align*}
        \vert \cK_N\vert  
        &\le \frac{q_\tau}{\tau}\bigg[\tau^{N+1}\vert \chi\Delta_yu_N \vert +\vert \nabla_y\chi\vert~\vert \exp_y^{-1}(x)\vert~\sum_{j=0}^N\tau^{j} \vert u_j\vert
        +2~\vert \nabla_y\chi\vert\sum_{j=0}^N\tau^{j+1}~\vert \nabla_y u_j\vert + \vert \Delta_y\chi\vert~\sum_{j=0}^N\tau^{j+1} \vert u_j\vert\bigg] \\
        &\le \frac{q_\tau}{\tau}\bigg[ 
        r_0~\vert \nabla_y\chi\vert~\vert  u_{0}\vert
        +\sum_{j=1}^{N}\left(r_0~\vert \nabla_y\chi\vert~\vert u_{j}\vert +2~\vert \nabla_y\chi\vert~\vert \nabla_y u_{j-1}\vert+\vert \Delta_y\chi\vert~\vert u_{j-1}\vert\right)T^{j} \\
        &\quad+ \left(\vert \chi\Delta_yu_N \vert +2~\vert \nabla_y\chi\vert~\vert \nabla_y u_{N}\vert+\vert \Delta_y\chi\vert~\vert u_{N}\vert\right)T^{N+1}
        \bigg]
     \end{align*}
     each power of $\tau$ being bounded by the same power of $T$.
     Similarly to our argument when $|v|\leq r_0$, by construction of the annulus $B_{2r_0}(x)\backslash B_{r_0}(x)$, $H$ is $C^\infty_b$ inside, and as a  consequence, each coefficient of the polynomial in $T$ above can be bounded uniformly on the annulus by a constant $K_2(x,N,r_0)$. We can then derive the bound
     \begin{align*}
        \vert \cK_N\vert  
        &\le \frac{q_\tau}{\tau}K_2(x,N,r_0)\sum_{j=0}^{N+1}T^{j} \le \frac{q_\tau}{\tau}K_2(x,N,r_0)(N+2)(1+T^{N+1})
        \end{align*}
    In turn, this bound can be rewritten as 
    \begin{align*}
        \vert \cK_N\vert  
		&\le C_2(x,N,r_0,T)~\frac{q_\tau}{\tau} = (4\pi)^{-d/2}C_2(x,N,r_0,T)~\tau^{-1-d/2}e^{-\varsigma/(2\tau)},
     \end{align*}
	 where $ C_2(x,N,r_0,T)=K_2(x,N,r_0)(N+2)(1+T^{N+1})$ is constant that depends polynomially on $T$ (with degree $N+1$).
     
     Now note that for $\tau >0$ we can write $\tau^{-1-d/2}e^{-\varsigma/(2\tau)} = \tau^{N-d/2}e^{-\varsigma/(4\tau)} \tau^{-1-N}e^{-\varsigma/(4\tau)}$ 
	 where in particular the map $\tau \mapsto \tau^{-(N+1)}e^{-\varsigma/(4\tau)}$ is bounded on $(0,\infty)$, with a maximum at $\tau = \varsigma/(4(N+1))$. Hence,
	$$ \tau^{-1-d/2}e^{-\varsigma/(2\tau)} 
	\le (e\varsigma/(4(N+1)))^{-(N+1)}~\tau^{N-d/2}e^{-\varsigma/(4\tau)}\le 
	C_3(r_0,N)\tau^{N-d/2}e^{-\varsigma/(4\tau)}, $$
	where $C_3(r_0,N) = (e~r_0^2/(8(N+1)))^{-(N+1)}$ since  $r_0\leq |v|<2r_0$. This in turn yields, for the region $r_0\leq |v|<2r_0$, the bound, 
		\begin{align}\label{eq:defect bound exterior}
        \vert \cK_N\vert  
		&\le (4\pi)^{-d/2}C_2(x,N,r_0,T)C_3(r_0,N)~\tau^{N-d/2}e^{-\varsigma/(4\tau)}
     \end{align}

	 Noting that~\eqref{eq:defect bound interior} also yields in the region $|v|<r_0$ the bound $\vert\mathcal{K}_N\vert \le C_1(x,N,r_0) (4\pi)^{-d/2} \tau^{N-d/2}e^{-\varsigma/(4\tau)}$, we can combine it with the bound \eqref{eq:defect bound exterior} obtained in the region $r_0\leq |v|<2r_0$, to yield a total bound on the defect $\mathcal{K}_N$:
	 \begin{equation}\label{eq:defect bound}
         |\mathcal{K}_N|\leq C_4(x,N,r_0,T) ~\tau^{N-d/2}e^{-\varsigma /(4\tau)},
     \end{equation}
     where $C_4(x,N,r_0,T) = (4\pi)^{-d/2}\max\lbrace C_1(x,N,r_0) ; C_2(x,N,r_0,T)C_3(r_0,N)\rbrace$.

     Next, in preparation to apply Duhamel's principle, we set up an initial value problem of the solution $\cR_N = H - H_N$,
     $$ (\partial_\tau - \Delta_y)\cR_N(x,y;\tau) = -\cK_N(x,y;\tau),\quad  \cR_N(x,\cdot;0) = 0. $$
     The initial condition is realised since $H_N(x,\cdot\:;0)$ is $\delta_x$, which is precisely the initial condition of the heat kernel $H$.

     Moving forward, and setting $P_\tau = e^{\tau\Delta_y}$ the formal semigroup of the generator $\Delta_y$, 
     \begin{align*}
         \dfrac{\mathrm{d}}{\mathrm{d}s}(P_{\tau-s}\cR_N(x,\cdot;s)) &= -P_{\tau-s}\Delta_y\cR_N(x,\cdot\:;s) + P_{\tau-s}\partial_s \cR_N(x,\cdot\:;s)\\
         &=-P_{\tau-s}(\partial_s - \Delta_y)\cR_N(x,\cdot\:;s)\\
         &=-P_{\tau-s}\cK_N(x,\cdot;s).
     \end{align*}
     Integrating from 0 to $\tau$ reveals the solution in kernel form
     $$ \cR_N(x,y;\tau) = -\int_0^\tau\int_M \cK_N(x,z;s)H(y,z;\tau-s)\mathrm{dvol}_M(z)\mathrm{d}s. $$
     Applying standard short time bounds on the heat kernel (see e.g., \cite[Corollary 15.47 and Eq. (15.49)]{grigoryan2009heat}) and the defect bound \eqref{eq:defect bound} provides
	 \begin{align*}
		|\cR_N(x,y;\tau)| 
		&\leq C_5 C_4(x,N,r_0,T)  \int_0^\tau\int_M s^{N-d/2}e^{-\varsigma/(4s)}(\tau-s)^{-d/2}e^{-2\varsigma/(4 (\tau-s))}\mathrm{dvol}_M\mathrm{d}s\\
		& \leq C_5 C_4(x,N,r_0,T)  \int_0^\tau \int_M (\tau-s)^{-d/2}s^{N-d/2}\exp\left( -\dfrac{d_\mathsf{g}^2(y,z)}{8(\tau-s)} - \dfrac{d_\mathsf{g}^2(x,z)}{8s}\ \right)\mathrm{dvol}_M(z)\mathrm{d}s,
	 \end{align*}
     for some constant $C_5$ depending on the geometry of $M$. To conclude, we apply \Cref{corr:gaussian convolution}, onto the convolution to conclude that, for some constant $ K_{\mathrm{Int}}>0$ depending on the geometry of $M$ only,
     \begin{align*}
         |\cR_N(x,y;\tau)| 
         &\leq 2^{d/2}K_{\mathrm{Int}} C_5 C_4(x,N,r_0,T)  \int_0^\tau(\tau-s)^{-d/2}s^{N-d/2}\left(\dfrac{s(\tau-s)}{\tau}\right)^{d/2}\exp\left(-\dfrac{d_\mathsf{g}^2(x,y)}{16\tau}\right)\mathrm{d}s\\
         &= 2^{d/2}K_{\mathrm{Int}} C_5 C_4(x,N,r_0,T)  \exp\left(-\dfrac{d_\mathsf{g}^2(x,y)}{16\tau}\right) \tau^{-d/2}\int_0^\tau s^N \mathrm{d}s\\
         &= 2^{d/2}K_{\mathrm{Int}} C_5 C_4(x,N,r_0,T)(N+1)^{-1}  ~\tau^{N+1-d/2}\exp\left(-\dfrac{d_\mathsf{g}^2(x,y)}{16\tau}\right),
     \end{align*}
     thus concluding the proof by setting $K_N(x,r_0,T)=2^{d/2}K_{\mathrm{Int}} C_5 C_4(x,N,r_0,T) (4\pi)^{d/2}(N+1)^{-1}$. 
\end{proof}

\begin{proof}[Proof of \Cref{lem:longtime}]
    From the spectral expansion, it holds that 
    \begin{align*} |H(x,y;\tau) - \Hlt_N(x,y;\tau)|&=\left|\sum_{i={N+1}}^\infty e^{-\lambda_i \tau} e_i(x)e_i(y) \right|.
    \end{align*}
    Write $e^{-\lambda_i\tau} = e^{-\lambda_i(\tau-T/2)}e^{-\lambda_iT/4}e^{-\lambda_iT/4}$.
    Since $\tau \ge T > T/2$ and $\lambda_i \ge \lambda_{N+1}$ for every $i\ge N+1$, we have $e^{-\lambda_i(\tau-T/2)}\le e^{-\lambda_{N+1}(\tau-T/2)}$ on the range of summation, and Cauchy--Schwarz gives 
    \begin{align*} 
        &|H(x,y;\tau) - \Hlt_N(x,y;\tau)| \\
        &\leq e^{-\lambda_{N+1}(\tau-T/2)}\sqrt{\sum_{i=N+1}^\infty \left(e^{-\lambda_iT/4}e_i(x)\right)^2}\sqrt{\sum_{i=N+1}^\infty \left(e^{-\lambda_iT/4}e_i(y)\right)^2}.
    \end{align*}
    The remainder of our argument is split into two case: first the case when $T\leq1/2$, then 
    $$ \sum_{i=N+1}^\infty e^{-\lambda_iT/2}e_i(x)e_i(x) \leq H(x,x;T/2) \leq KT^{-d/2} $$
    by using standard heat kernel diagonal estimates as $T<1$. For the other case when $T>1/2$, it is clear that
    \begin{align*}
        \sum_{i=N+1}^\infty e^{-\lambda_iT/2}e_i(x)^2 &= e^{-\lambda_{N+1}T/2 + \lambda_{N+1}/2}\sum_{i=N+1}^{\infty} e^{-\lambda_i /2} e_i(x)^2\\
        &\leq e^{\lambda_{N+1}/2}e^{-\lambda_{N+1}T/2} H(x,x;1/2) \\
        &\leq Ke^{-\lambda_{N+1}T/2}\\
        &\leq KT^{-d/2}
    \end{align*}
    since $M$ is compact, completing the proof.
\end{proof}

\begin{proof}[Proof of \Cref{cor:cov_error}]
	On the one hand, since $\kappa > \sqrt{\alpha_\nu/T}$, we have the bound $(\kappa\sqrt{T})^{-1} < \alpha_\nu^{-1/2}$. On the other hand, following \eqref{eq:mat_heat}, we have, for any $n\in\N$ and $\rho \ge 0$
	\begin{equation*}
	\rho^n\mathrm{Mat}_\nu(\rho)
	=\frac{1}{\Gamma(\nu)}\int_0^\infty \tau^{\nu-1}e^{-\tau}\rho^n e^{-\frac{\rho^2}{4\tau}}\dd\tau
\end{equation*}
Noting then that the map $\rho \mapsto \rho^n e^{-\frac{\rho^2}{4\tau}}$ has a global maximum on $\R_+$, achieved at $\rho = \sqrt{2n\tau}$, we have the bound
\begin{equation*}
	\rho^n\mathrm{Mat}_\nu(\rho)
	\le \frac{1}{\Gamma(\nu)}\int_0^\infty \tau^{\nu-1}e^{-\tau}(2n\tau)^{n/2}e^{-n/2}\dd\tau = \left(\frac{2n}{e}\right)^{n/2}\frac{\Gamma(\nu+n/2)}{\Gamma(\nu)}, \quad \rho \ge 0.
\end{equation*}
Applying both bounds to the error bound obtained in \Cref{prop:cov_error} yields the claim by taking
     \begin{align*}
    \tilde K(r_0,\nu,x)
	=K(r_0,\nu,x)\bigg[& \left(\frac{6}{e}\right)^{3/2}\frac{\Gamma(\nu+3/2)}{\Gamma(\nu)}
	+\left(\frac{2}{e}\right)^{1/2}\frac{\Gamma(\nu+3/2)}{\Gamma(\nu+1)}
	+  \alpha_\nu^{-1/2}\big(
		1
	+C(\nu)\big)
	\bigg].
     \end{align*}
\end{proof}

\section{Auxiliary results}

\begin{lemma}\label{lemma:gaussian volume}
    Let $M$ be a compact manifold. There exists $K_{\mathrm{Int}}>0$ depending on the geometry of $M$  such that for any $x\in M$ and $\lambda >0$,
    $$ \int_M e^{-d^2_{\mathsf{g}}(x,z)/\lambda}\mathrm{dvol}_M(z)\leq K_{\mathrm{Int}} \lambda^{d/2}. $$
\end{lemma}
\begin{proof}
    Let $r \leq \mathrm{diam}(M)$ and let $B_r(x)$ be the geodesic ball of radius $r$ centred at $x$. 
    Since $M$ is compact we have th following uniform volume growth bound $\mathrm{vol}(B_x(r)) \leq K_{\mathrm{Ball}} r^d$. This can be realised as an application of the Bishop--Gromov inequality with bounded Ricci curvature from below $\mathrm{Ric}\geq -K\mathsf{g}$ for some $K>0$, and then use compactness to bound the volume integral.
    By enlarging the constant $K$, as $M$ is compact, this can be reformulated as a global result 
    $\mathrm{vol}(B_x(r)) \leq K_{\mathrm{Ball}} r^d$ which depends upon the diameter of $M$. Now define the sequence
    $A_k =\{z:k\sqrt{\lambda} \leq d_\mathsf{g}(x,z)\leq (k+1)\sqrt{\lambda}  \}$ for $k \in \mathbb{N}_0$. Then
    $$ \mathrm{vol}(A_k) = \int_{A_k}\mathrm{dvol}_M  = \mathrm{vol}(B_x((k+1)\sqrt{\lambda})) - \mathrm{vol}(B_x(k\sqrt{\lambda})) \leq K_{\mathrm{Ball}}(k+1)^d\lambda^{d/2}. $$
    Hence, using the volume growth estimate,
    \begin{align*}
        \int_M e^{-d^2(x,z)/\lambda}\mathrm{dvol}_M(z) &= \sum_{k=0}^\infty \int_{A_k} e^{-d_\mathsf{g}^2(x,z)/\lambda} \mathrm{dvol}_M(z)
        \leq K_{\mathrm{Ball}}\sum_{k=0}^\infty e^{-k^2}(k+1)^d\lambda^{d/2}= K_{\mathrm{Int}}\lambda^{d/2}
    \end{align*}
     where we set $K_{\mathrm{Int}}=K_{\mathrm{Ball}}\sum_{k=0}^\infty e^{-k^2}(k+1)^d<\infty$.
    
    We briefly note here also that since $M$ is compact, the sets $A_k$ will eventually become empty after some index $k'$ as the diameter is finite. Regardless, the upper bound on the integral still holds.
\end{proof}

\begin{corollary}\label{corr:gaussian convolution}
    For $x,y \in M$, $a,b>0$ and $0<s<t$, we have the convolution estimate
    $$ \int_M \exp\left( -\dfrac{d_\mathsf{g}^2(x,z)}{bs} - \dfrac{d_\mathsf{g}^2(y,z)}{a(t-s)} \right)\mathrm{dvol}_M(z) \leq K_{\mathrm{Int}}\left(\frac{2s(t-s)}{t}\right)^{d/2}\exp\left( -\dfrac{d_\mathsf{g}^2(x,y)}{2\max\{a,b\}t} \right) $$
    where $K_{\mathrm{Int}}>0$ is the same constant as in \Cref{lemma:gaussian volume}.
\end{corollary}
\begin{proof}
    Denote by $\cA(z) = \frac{d_\mathsf{g}^2(y,z)}{a(t-s)}$ and $\cB(z) = \frac{d_\mathsf{g}^2(x,z)}{bs}$. By triangle inequality,
    $$ d_\mathsf{g}(x,y) \leq d_\mathsf{g}(x,z) + d_\mathsf{g}(y,z) = \sqrt{bs\cB(z)} + \sqrt{a(t-s)\cA(z)}. $$
    Since $bs$, $a(t-s)$, $\cA(z)$, and $\cB(z)$ are all positive, by the Cauchy--Schwarz inequality we have that 
    \begin{equation}\label{eq:gaussian ineq}
        d_\mathsf{g}^2(x,y) \leq (bs + a(t-s))(\cA(z) + \cB(z)). 
    \end{equation}
    Now to deal with the Gaussian integral we split it and use~\eqref{eq:gaussian ineq} to get
    \begin{align*}
        \int_M e^{-\cA(z) - \cB(z)}\mathrm{dvol}_M(z)  &=\int_M e^{-(\cA(z)+\cB(z))/2}e^{-(\cA(z)+\cB(z))/2}\mathrm{dvol}_M(z)\\
		&\le \exp\left( -\dfrac{d_\mathsf{g}^2(x,y)}{2(bs+a(t-s))} \right)\int_M e^{-(\cA(z)+\cB(z))/2}\mathrm{dvol}_M(z) \\
        &\leq \exp\left( -\dfrac{d_\mathsf{g}^2(x,y)}{2(bs+a(t-s))} \right)\min\left\{ \int_M e^{-\cA(z)/2}\mathrm{dvol}_M(z),\int_M e^{-\cB(z)/2}\mathrm{dvol}_M(z) \right\}
    \end{align*}
	And using~\Cref{lemma:gaussian volume} we get 
	    \begin{align*}
        \int_M e^{-\cA(z) - \cB(z)}\mathrm{dvol}_M(z)  
        &\leq \exp\left( -\dfrac{d_\mathsf{g}^2(x,y)}{2(bs+a(t-s))} \right)K_{\mathrm{Int}} \min\left\{ (t-s)^{d/2},s^{d/2}  \right\}\\
        &= K_{\mathrm{Int}}\min\{t-s,s\}^{d/2}\exp\left( -\dfrac{d_\mathsf{g}^2(x,y)}{2(bs+a(t-s))} \right).
    \end{align*}

    To finish, we note that $bs+a(t-s) \leq \max\{a,b\}t$ and that $\min\{t-s,s\} \leq 2(s(t-s))/t$ to conclude that
	\begin{align*}
        \int_M e^{-\cA(z) - \cB(z)}\mathrm{dvol}_M(z)  
        &\leq K_{\mathrm{Int}}\left(\frac{2s(t-s)}{t}\right)^{d/2}\exp\left( -\dfrac{d_\mathsf{g}^2(x,y)}{2\max\{a,b\}t} \right).
    \end{align*}
	 which concludes the proof.
\end{proof}

\section{Particular cases}\label{app:cases}

\subsection{Euclidean spaces}
\label{sec:euclidean}
Let $M = \R^d$. 
Note that $\R^d$ forms a group under translation (that is, addition of vectors), and acts on itself transitively via this operation. 
We say that $\cZ$ is \emph{stationary} if it is $\R^d$- invariant in the sense of \Cref{def:G-invariance}.
By definition, the mean is constant and, by taking $g = y \in \R^d$, we have 
\begin{align*}
    C(x,y) = C(x-y,0),
\end{align*}
so the covariance depends solely on the difference $x-y$. 
Note that it does not only depend on the distance, as the orbits of the diagonal action are 
\begin{align*}
    \cO_{(x,y)} = \{(x+z,y+z): z \in \R^d\}.
\end{align*}
The level set of the distance function are 
\begin{align*}
    \Sigma_r = \{(x,y) \in \R^d \times \R^d: \|x-y\|_{\R^d} = r\}. 
\end{align*}
We see that the diagonal action is not transitive on the level set. 
Indeed, consider $(0,e_1)$ and $(0,e_2)$, where $e_1,e_2$ are the first two unit vectors. 
There is no $z \in \R^d$ such that $(z,e_1+z) = (0,e_2)$.

To remedy this, we need to add rotations, i.e., to choose a different group to act on $\R^d$. 
We work with the special Euclidean group, also known as the group of roto-translations. 
It is denoted by $\operatorname{SE}(d)$ and  consists of pairs $(R,z)$ with
$R\in \operatorname{SO}(d)$ and $z \in \R^d$, acting by 
\begin{align*}
    (R,z)\cdot x = Rx + z.
\end{align*}
The action is transitive and isometric.
If $\cZ$ is $\operatorname{SE}(d)$-invariant, then 
applying the two steps of the action in turn,
\begin{align*}
    C(x,y) = C(x-y,0) = C(R(x-y),0),
\end{align*}
for all $R \in \operatorname{SO}(d)$, so that $C$ is constant on spheres, and thus $C(x,y) = f(\|x-y\|_{\R^d})$ for some function $f\colon \R \to \R$.
 We note that $\operatorname{SE}(d)$ acts transitively on the level sets of the distance function. 
The Euclidean space is, as noted before, two-point homogeneous, and to specify an $\operatorname{SE}(d)$-invariant Gaussian field it suffices to specify a positive definite function of a scalar argument as a covariance function.
The Whittle--Mat\'ern covariance
\eqref{eq:matern} is an example of a field like this. 

\subsection{The sphere}
\label{sec:sphere}
Another two-point homogeneous space is the sphere, $\IS^2$. 
It is acted transitively and isometrically upon by $\operatorname{SO}(3)$. 
The geodesic distance function on the sphere is given by 
\begin{align*}
    d_{\IS^2}(x,y) = \arccos((x,y)_{\R^3}),
\end{align*}
where $(\cdot,\cdot)_{\R^3}$ is the Euclidean inner product. 

In contrast to the Euclidean case, the isometry group of the sphere contains no subgroup playing the role of translations, so there is a single invariance notion rather than two, and the convention is to call it isotropy \cite{LS15,Marinucci2011}.

Given $x,y\in\IS^2$ there exists $R\in\operatorname{SO}(3)$ with $Rx=y$. 
It is not unique, since the stabiliser of $x$ is a copy of $\operatorname{SO}(2)$. 
Thus, $\mu$ is constant by definition. 
For the covariance, we note that $\operatorname{SO}(3)$ acts transitively on $\Sigma_r$. 
Indeed, if $(x,y), (x',y') \in \IS^2$ are such that $d_{\IS^2}(x,y) = d_{\IS^2}(x',y') = r$, then there is a $R_1 \in \operatorname{SO}(3)$ such that $R_1 x = x'$, taking us to the point $(x',R_1y)$. 
There is now a subset of $\operatorname{SO}(3)$ leaving $x'$ fixed, that is, the set of rotations around it. 
As the points share the same distance, we have that 
$(x,y)_{\R^3} = (x',y')_{\R^3}= (x',R_1 y)_{\R^3}$,
meaning that $R_1 y$ and $y'$ share the same angle from $x'$. 
This means in turn that $R_1 y$ can be taken to $y'$ by a rotation $R_2$ around $x'$, which leaves $x'$ unchanged. The final rotation is thus $R = R_2 R_1$, so the diagonal action is transitive on $\Sigma_r$, and the covariance function thus only depends on the geodesic distance $d_{\IS^2}$.
In particular, the marginal variance $C(x,x)$ is constant. 

This is worth emphasising, because it determines how much spherical intuition transfers. 
The two properties that make spherical fields convenient to work with, that stationarity and isotropy coincide, and that invariant covariances are functions of distance, are both consequences of a group action that a general domain does not possess.
The sphere therefore lies on the same side of the dividing line as $\R^d$, and has in some sense more in common with the Euclidean case than with the general Riemannian setting.

\subsection{Homogeneous spaces}
\label{sec:homogeneous}

Let $G$ be a Lie group acting on $M$ transitively and by isometries. 
$M$ is then a \emph{$G$-homogeneous space}. \Cref{def:G-invariance} applies unchanged using $G$. 
As there is a transitive action, the mean and the marginal variance are both constant by definition. 

However, as homogeneous spaces are generally not two-point homogeneous, we cannot conclude that the covariance function generally is only a function of the geodesic distance. 
Instead, it is constant on the orbits of the diagonal action of $G$ on $M \times M$. 
We have, in fact, seen this in the case of $\R^d$. 
$\R^d$ is trivially an $\R^d$-homogeneous space, but it is not two-point homogeneous under the $\R^d$ action. 
Consequently, the covariance function depends on the difference, which is constant on the orbit, but \emph{not} the distance function only. 

An example of a homogeneous space is the \emph{flat torus} $\IT^d = (\IS^1)^d$ which is an $\R^d$-homogeneous space. 
Non-flat examples of spaces that are homogeneous but not two-point homogeneous include
\begin{example}[Products]
    \label{ex:product}
    Let $M = \IS^2\times\IS^3$ with the product metric, on which $G = \operatorname{SO}(3)\times\operatorname{SO}(4)$ acts transitively by isometries.
    The diagonal invariants of a pair $\big((x_1,x_2),(y_1,y_2)\big)$ are the two angles $\omega_1 = d_{\IS^2}(x_1,y_1)$ and $\omega_2 = d_{\IS^3}(x_2,y_2)$ \emph{separately}, since the two factors are acted on independently.
    The geodesic distance on the product is $\sqrt{\omega_1^2+\omega_2^2}$, so each level set $\Sigma_r$ is a one-parameter family of orbits and $G$ is not transitive on it. Invariant covariances are functions  $f(\omega_1,\omega_2)$ of two arguments. 
\end{example}

\begin{example}[Orbit spaces in compact Lie groups]
    \label{ex:lie}
    Let $G$ be a compact Lie group that acts on itself via the conjugation action $h\cdot g = hgh^{-1}$. 
    The stabiliser of an element $h \in G$ is the set of elements that leave $h$ unchanged, that is, 
    \begin{align*}
        Z_h = \{g \in G: ghg^{-1} = h\}.
    \end{align*}
    The orbit of an element $h \in G$ is a compact manifold, which is also homogeneous under the identification
    \begin{align*}
        \cO_h = G/Z_h. 
    \end{align*}
    By equipping $G$ with a bi-invariant metric, we can induce a Riemannian metric on $\cO_h$. 
    As a concrete example, let us consider $\operatorname{SO}(5)$, that is, the rotations in five dimensions, equipped with the bi-invariant metric induced by the trace of matrix products. 
    In $\operatorname{SO}(5)$, a generic rotation $R$ is characterized by two angles $\theta_1$ and $\theta_2$, and a line kept fixed. 
    Thus, such a rotation matrix is block-diagonal, and with two blocks that are two-dimensional rotation matrices and one $1\times1$-block consisting only of a $1$, and it thus commutes with elements of $\operatorname{SO}(2) \times \operatorname{SO}(2) \times 1 \cong \IT^2$, that is, the flat torus, where each component is understood to act on one block of $R$. 
    The corresponding orbit space is thus 
    \[
    \cO_R = \operatorname{SO}(5)/( \operatorname{SO}(2)\times  \operatorname{SO}(2)).
    \]
   This is the eight-dimensional space of all ordered pairs of mutually orthogonal oriented $2$-planes inside $\R^5$.  
\end{example}
\begin{example}[Grassmannians]
    Another example is the Grassmannians. 
    A Grassmannian, denoted by $\operatorname{Gr}(k,n)$
    is the space of all $k$-dimensional linear subspaces in a fixed $n$-dimensional space. 
    Geometrically, we can interpret it as the homogeneous space 
    \begin{align*}
        \operatorname{Gr}(k,n) = \operatorname{SO}(n)/(\operatorname{SO}(k)\times \operatorname{SO}(n-k)).
    \end{align*}
    This is because to pick out a single $k$-dimensional linear subspace in $\R^n$, we can simply choose rotations of $\R^n$ and quotient out the rotations in that plane, $\operatorname{SO}(k)$ and the rotations that leave that plane untouched, that is, $\operatorname{SO}(n-k)$. 
    As long as $2\leq k \leq n-2$, the Grassmannians are not two-point homogeneous. 
\end{example}
\begin{example}[Berger sphere]
    \label{ex:bergers3}
    The Berger sphere is a deformed $\IS^3$, that is, it is not equipped with the standard metric. 
    The metric is constructed by identifying $\IS^3$ with the Lie group of two-dimensional complex unitary matrices with determinant one, $\operatorname{SU}(2)$. 
    Equipping $\operatorname{SU}(2)$ with the standard bi-invariant metric (corresponding to the standard round metric on $\IS^3$). 
    The orthonormal basis elements of the Lie algebra $\mathfrak{su}(2)$ are denoted by $X_1, X_2, X_3$. 
    The Berger metric is now the metric in which $\{X_1, X_2, (1/\xi) X_3\}$ is orthonormal, for some $\xi \in (0,\infty) \setminus\{1\}$. 
    The Berger sphere is homogeneous, but not two-point homogeneous. 
\end{example}

These examples fail two-point homogeneity for a reason opposite to the one that concerns us in \Cref{sec:invariance}, in that the isometry group is large, whereas on general Riemannian manifolds, it is trivial. Nevertheless, they inherit certain convenient properties, such as constant marginal variance and mean.

\end{document}